\documentclass[11pt,letterpaper]{amsart}
\usepackage{xcolor}
\usepackage[draft]{todonotes} 
\usepackage[english]{babel}
\usepackage[T1]{fontenc}
\usepackage[latin1]{inputenc}
\usepackage{amsmath,amssymb,mathrsfs,amsthm, tikz-cd,mathrsfs}
\usepackage{soul}
\usepackage{epsfig}
\usepackage{hyperref}

\usepackage{graphicx}
\usepackage{xypic}
\usepackage{enumitem}
\usepackage{datetime}
\usepackage{xcolor}
\usepackage{fancyhdr}

\usepackage{hyperref} 
\hypersetup{
    colorlinks=true,
    linkcolor=blue,
    urlcolor=red,
    pdftitle={},
    }

\newtheorem{theorem}{Theorem}[section]
\newtheorem*{theorem*}{Theorem}
\newtheorem{proposition}[theorem]{Proposition}
\newtheorem{lemma}[theorem]{Lemma}

\newtheorem{corollary}[theorem]{Corollary}
\newtheorem{definition}[theorem]{Definition}
\newtheorem{example}[theorem]{Example}
\newtheorem{remark}[theorem]{Remark}

\newcommand{\C}{\mathbb{C}}

\newcommand{\Z}{\mathbb{Z}}

\newcommand{\s}{\mathbb{S}^1}

\newcommand{\R}{\mathbb{R}}

\newcommand{\vf}{\varphi}

\newcommand{\Q}{\mathbb{Q}}

\newcommand{\m}{\omega}

\newcommand{\e}{\textbf{e}}

\newcommand{\sn}{\operatorname{sn}}

\newcommand{\cs}{\operatorname{cs}}

\begin{document}
\title{Finite elliptic sums and twisted Kronecker--Eisenstein series} 


\thanks{ 
}

\author{Mounir Hajli}

\address{Westlake University, China}

\email{hajlimounir@gmail.com}

            \date{
            }
            
            \maketitle 
            
\begin{abstract}

We develop a framework for finite elliptic sums weighted by generalized Dirichlet characters on quotients of lattices in the complex plane. The main ingredient is a family of twisted Kronecker--Eisenstein series, constructed from generalized Gauss sums and associated with periodic functions on lattice quotients. We establish their transformation properties and derive summation formulas that express finite weighted sums of elliptic functions in terms of the Taylor coefficients of the corresponding twisted Kronecker series and the residues of the summand. These results provide a general method for evaluating finite elliptic sums and extend classical summation identities for trigonometric functions.

As applications, we establish elliptic Verlinde-type formulas for finite sums of even powers of the Jacobi elliptic function $\operatorname{sn}$, and derive explicit evaluations of twisted sums involving $\operatorname{sn}$ and $\operatorname{cs}$. 
Finally, we show how the resulting elliptic identities degenerate, as the elliptic modulus tends to zero, to classical finite trigonometric sums, thereby connecting our results with arithmetic and spectral formulas involving Dirichlet characters.
\end{abstract}


\section{Introduction}

This work develops a theory of finite sums of twisted elliptic functions associated with quotients of lattices in $\mathbb{C}$, together with explicit evaluations and applications. The theory rests on three main ingredients. First, we extend the notion of Dirichlet characters to periodic functions on lattices in $\mathbb{C}$, defined modulo a sublattice. Second, we introduce twisted Kronecker--Eisenstein series associated with these periodic functions. Third, we construct a new object, denoted by $\mathfrak{G}$, which may be viewed as an elliptic analogue of the generating function associated with a Gauss sum. This object plays a central role in the explicit evaluation of finite twisted sums of elliptic functions.

Our main results provide summation formulas for finite lattice-character-twisted sums of elliptic functions built from Jacobi elliptic functions, such as $\operatorname{cs}(z)/\operatorname{sn}^{2g}(z)$. These formulas express the finite sums in terms of the principal parts of the summands and the residues of $\mathfrak{G}$, and thereby also yield identities involving certain infinite series.

Our work brings together two areas that, at first sight, may seem rather distant: the study of spectral zeta functions of cycle graphs and their twisted analogues, and the arithmetic theory of finite trigonometric sums.

On the spectral side, spectral zeta functions associated with cycle graphs and their connections with classical zeta and Dirichlet $L$-functions have been studied by Friedli, Friedli--Karlsson, Karlsson--M\"uller, and Xie--Zhao--Zhao \cite{friedli2016,friedlikarlsson2017,karlsson2025discrete,xie2024}.

A different, but closely related, perspective is provided by the arithmetic theory of finite trigonometric sums. In particular, the work of Berndt and his collaborators \cite{berndt2023,berndt2024evaluations,BerndtTrigonometric,BerndtMathAnn} investigates explicit evaluations of finite trigonometric sums and their character-twisted analogues. These studies involve, among other things, Gauss sums, cotangent sums, and arithmetic quantities such as class numbers.

The present work develops an elliptic framework encompassing finite sums of both kinds. More precisely, our theory applies to a broad class of twisted elliptic sums, including
\begin{align*}
\sum_{w\in(\Gamma/\Lambda^\vee)\setminus\{0\}}
\frac{\chi_\Gamma(w)}{\operatorname{sn}^{2g}(w)}
\quad\text{and}\quad
\sum_{w\in(\Gamma/\Lambda^\vee)\setminus\{0\}}
\chi_\Gamma(w)\frac{\operatorname{cs}(w)}{\operatorname{sn}^{2g}(w)},
\end{align*}
and, more generally,
\[
\sum_{w\in(\Gamma/\Lambda^\vee)\setminus\{0\}}
\chi_\Gamma(w)
\frac{\operatorname{sn}^a(bw)}{\operatorname{sn}^{a+1}(w)},
\]
where $\Gamma\subset\Lambda$ are lattices in $\mathbb{C}$, $b$ is a positive integer, and $\chi_\Gamma$ is the periodic $\Lambda^\vee$-function on $\Gamma$ associated with a Dirichlet character $\chi$ modulo $f$. Here, $\Lambda^\vee$ denotes the dual lattice of $\Gamma$ with respect to the pairing $\Pi_L$ (see Section~\ref{BasicKroneckerSeries} for its precise definition), and $\operatorname{sn}(z)=\operatorname{sn}(z,k)$ and $\operatorname{cs}(z)=\operatorname{cs}(z,k)$ are the Jacobi elliptic functions of modulus $k$. Our main results give explicit expressions for these sums in terms of the data described above.

An important feature of this theory is that it recovers the corresponding trigonometric sums in the degeneration $k\to0$, for which
\[
\operatorname{sn}(z,k)\longrightarrow\sin z,
\qquad
\operatorname{cs}(z,k)\longrightarrow\cot z.
\]
In this limit, the first two families of sums above lead, respectively, to the finite sums $L_{\mathbb{Z}/f\mathbb{Z}}(g,\chi)$ and $\widetilde{L}_{\mathbb{Z}/f\mathbb{Z}}(g,\chi)$ studied by Friedli, Friedli--Karlsson, Karlsson--M\"uller, and Xie--Zhao--Zhao, while the third family gives sums of the form
\[
S_1(f,\chi,a,b)
:=\sum_{0<n<f}
\chi(n)
\frac{\sin^a(b\pi n/f)}{\sin^{a+1}(\pi n/f)},
\]
which have been studied by Berndt and his collaborators under the assumption that $\chi$ is odd and subject to other appropriate conditions. Thus, the theory developed here provides a common framework for finite sums that have previously been studied from spectral, analytic, and arithmetic perspectives.

There is also a natural spectral motivation for considering these elliptic analogues. The spectral constructions associated with cycle graphs admit elliptic counterparts, in both continuous and discrete settings. From this viewpoint, the present work may be regarded as a higher elliptic analogue of the finite spectral sums studied by Friedli, Karlsson, M\"uller  and Xie--Zhao--Zhao. In particular, it extends the study of character-twisted finite sums beyond the trigonometric setting and provides a general summation principle for elliptic functions.

\section*{Main constructions and results}

We now describe the main constructions and results of the paper. Let $\Gamma\subset\Lambda$ be two lattices in $\mathbb{C}$. We first extend the notion of Dirichlet characters to periodic functions on lattice quotients $\Lambda/\Gamma$, or, equivalently, on $\Gamma/\Lambda^\vee$, by duality with respect to $\Pi_\Gamma$. In this setting, we introduce a natural analogue of Gauss sums, denoted by $G(w,\eta)$, where $w$ belongs to a quotient of lattices and $\eta$ is a periodic function defined modulo a lattice. We establish their basic properties, including orthogonality relations analogous to those satisfied by classical Gauss sums; see Section~\ref{par:periodicchi}.

In Section~\ref{sec:TKES}, we use these periodic functions to construct twisted Kronecker--Eisenstein series, thereby extending the classical theory to the setting of lattice quotients. Within this framework, we introduce the principal new object of the paper. Let $\chi$ and $\chi'$ be two Dirichlet characters, not both principal. We define
\[
\mathfrak{G}_1(z,\chi,\chi';\Lambda,\Gamma)
:=\sum_{\rho\in(\Gamma/\Lambda^\vee)\setminus\{0\}}
\chi_\Gamma(\rho)\,\chi'_\Gamma(\rho)\,
\mathscr{K}^\Gamma\bigl(z,(\kappa\circ v)(\rho)\bigr),
\]
where $\chi_\Gamma$ and $\chi'_\Gamma$ are the periodic functions associated with $\chi$ and $\chi'$, respectively, $\kappa\circ v$ is a natural isomorphism between $\Gamma/\Lambda^\vee$ and $\Lambda/\Gamma$, and $\mathscr{K}^\Gamma$ is the Kronecker function (see Sections~\ref{par:periodicchi} and~\ref{BasicKroneckerSeries}). When no confusion is possible, we simply write $\mathfrak{G}_1(z,\chi,\chi')$.

The function $\mathfrak{G}_1$ may be viewed as an elliptic analogue of the classical generating function
\[
\sum_{a=1}^{f}\chi(a)
\frac{e^{2\pi i az/f}}{e^{2\pi i z}-1},
\]
where $\chi$ is a nonprincipal Dirichlet character. In particular, its Laurent coefficients at the origin are expressed in terms of the coefficients of the Kronecker function. More precisely, they are given by
\[
\sum_{\rho\in\Gamma/\Lambda^\vee}
\chi_\Gamma(\rho)\,\chi'_\Gamma(\rho)\,
S_{j+1}\bigl(\Gamma;(\kappa\circ v)(\rho)\bigr),
\]
where $S_\ell(\Gamma,\varphi)$ denotes the coefficient of the corresponding Laurent expansion of $\mathscr{K}^\Gamma(z,\varphi)$ in the variable $z$.

Using this construction, we establish a general summation theorem that expresses finite twisted elliptic sums in terms of the Laurent coefficients of the summand and the coefficients associated with the twisted Kronecker--Eisenstein series.

\begin{theorem}[see Theorem~\ref{thmH}]
Let $\chi$ and $\chi'$ be two Dirichlet characters modulo $f$ and $f'$, respectively, not both principal. Let $H$ be an elliptic function with periods in $\Lambda^\vee$ and poles contained in $\Lambda^\vee$. Then
\[
\sum_{w\in(\Gamma/\Lambda^\vee)\setminus\{0\}}
G(w,\chi_\Gamma)G(w,\chi'_\Gamma)H(w)
=-\sum_{j=2}^{n}
h_{-j}\frac{S_j(\Gamma;\chi_\Gamma,\chi'_\Gamma)}{j!},
\]
where $h_{-j}$ are the coefficients in the Laurent expansion of $H$ at $z=0$,
\[
H(z)=\sum_{j=-n}^{\infty}h_jz^j,
\qquad h_{-n}\neq0.
\]
\end{theorem}

We also prove an extension of this result that allows $H$ to have poles at points other than the origin.

\begin{theorem}[see Theorem~\ref{thm:poleS}]
Let $H$ be $\Lambda^\vee$-periodic, with pole classes $S\ni0$ satisfying $S\cap\Gamma=\{0\}$. Then
\begin{align*}
\sum_{w\in(\Gamma/\Lambda^\vee)\setminus\{0\}}
&G(w,\chi_\Gamma)G(w,\chi'_\Gamma)H(w)\\
&=-\sum_{j\ge1}
h_{0,-j}\frac{S_j(\Gamma;\chi_\Gamma,\chi'_\Gamma)}{j!}
-\sum_{s\in S\setminus\{0\}}\sum_{j\ge1}
h_{s,-j}
\frac{\mathfrak{G}_1^{(j-1)}(s,\chi,\chi')}{(j-1)!},
\end{align*}
where $h_{s,-j}$ are the coefficients in the Laurent expansion of $H$ at $z=s$,
\[
H(z)=\sum_{j=-n}^{\infty}h_{s,j}(z-s)^j,
\qquad h_{s,-n}\neq0.
\]
\end{theorem}

\section*{Applications of the summation theorems and further results}

We begin by illustrating the applications of our summation theorems through the evaluation of the twisted sums
\[
\sum_{w\in L/\Omega}
\chi_L(w)\frac{\operatorname{cs}(w)}{\operatorname{sn}^{2g}(w)},
\]
where
\[
L=\mathbb{Z}(2K)+\mathbb{Z}\Bigl(\frac{4iK'}{f}\Bigr)
\supset
\Omega=\mathbb{Z}(2K)+\mathbb{Z}(4iK'),
\]
$K=K(k)$ and $K'=K(\sqrt{1-k^2})$ are the complete elliptic integrals of the first kind, and $\chi_L$ is the $\Omega$-periodic function associated with a Dirichlet character modulo an odd integer $f\geq3$. The function $\operatorname{cs}(z)/\operatorname{sn}^{2g}(z)$ is elliptic with respect to $\Omega$, with poles at $0$ and $2iK'$ modulo this lattice. Applying Corollary~\ref{cor:sumSchi}, we obtain
\begin{equation}\label{eq:eqchi1}
\begin{split}
\sum_{w\in(L/\Omega)\setminus\{0\}}
\chi_L(w)\frac{\operatorname{cs}(w)}{\operatorname{sn}^{2g}(w)}
={}&-\frac{G_\chi}{f}
\sum_{j=0}^{g}c_{g,j}
\sum_{m=1}^{f-1}\overline{\chi}(m)
\Biggl(
\Phi_{2j+1}(m,0)
+\Phi_{2j+1}\Bigl(m,\tfrac12\Bigr)
\Biggr),
\end{split}
\end{equation}
where, for a positive integer $n$, $m\in\mathbb{Z}$, and $x\in\mathbb{Q}$, we set
\[
\Phi_n(m,x)
:=\mathbf{e}(x)
\sum_{\substack{a\in\mathbb{Z}\\b\in\mathbb{Z}+fx}}^{\!e}
\frac{\mathbf{e}(mb/f)}
{\bigl(b\frac{\omega_1}{f}+a\omega_2\bigr)^n}.
\]
See the first part of Section~\ref{sec:cssn} for the details.

As a second application, we consider twisted sums associated with the elliptic function
\[
\frac{\operatorname{sn}^a(bz)}{\operatorname{sn}^{a+1}(z)},
\]
where $a$ is odd and $b$ is even. This function is elliptic with respect to $
P=\mathbb{Z}(2K)+\mathbb{Z}(2iK').
$
In Section~\ref{sec:Hab}, we derive an expression for
\[
\sum_{w\in L/P}\chi_L(w)
\frac{\operatorname{sn}^a(bw)}{\operatorname{sn}^{a+1}(w)},
\]
where
 $
L=\mathbb{Z}(2K)+\mathbb{Z}\Bigl(\frac{2iK'}{f}\Bigr),
$
with $f\geq3$ an odd integer and $\chi_L$ is associated with an odd nonprincipal Dirichlet character. The resulting formula is expressed in terms of values of twisted Kronecker--Eisenstein series.

\medskip

\subsubsection*{Elliptic Verlinde-type formulas}
The remaining results are somewhat independent of the general summation theory developed above and provide further applications of elliptic-function methods to finite sums. In Section~\ref{sec:verlinde}, we establish elliptic Verlinde-type formulas; see Theorem~\ref{thm:mainV}. These formulas provide a new approach to the study of certain classical finite elliptic sums.  The study of classical Verlinde sums has recently attracted renewed interest. In this connection, we mention the recent work of Jorgenson, Smajlovi{\'c}, and Karlsson, who introduced and studied generalizations of Verlinde sums; see \cite{JorgensonKarlssonSmajlovic2026,JorgensonKarlssonSmajlovic2026b}. Our results on elliptic Verlinde sums may be viewed as part of this broader direction, extending the study of such finite sums to the setting of Jacobi elliptic functions.

More precisely, for an arbitrary lattice $\Lambda\supset L$ of finite index $n$, Theorem~\ref{thm:mainV} expresses the sum
\[
\sum_{w\in(\Lambda/L)\setminus\{0\}}
\operatorname{sn}^{-2g}(w)
\]
in terms of the Eisenstein sums associated with $\Lambda$ and $L$, together with the coefficients $c_\ell^{(g)}$ in the Laurent expansion of
$
\frac{z^{2g}}{\operatorname{sn}^{2g}(z)}.
$
In particular, the resulting expression belongs to the $\mathbb{Q}$-algebra generated by $u=k^2$, $G_2(\Lambda)-nG_2(L)$, $G_4(\Lambda)$, and $G_6(\Lambda)$, where $G_{2k}(\Lambda)$ and $G_{2k}(L)$ denote the corresponding Eisenstein sums.

As a consequence, taking $
\Lambda=L_N:=L+\mathbb{Z}\frac{2K}{N}
$
and passing to the trigonometric limit $u\to0^+$, we recover the classical Verlinde-type formulas (see, for example, \cite{Zagier1996}):
\begin{align*}
V_g(N)
:=\sum_{m=1}^{N-1}\frac1{\sin^{2g}(\pi m/N)}
={}&
2\sum_{\ell=0}^{g-1}
(-1)^{\ell-g+1}2^{2(g-\ell)}
\frac{B_{2(g-\ell)}}{(2(g-\ell))!}
c_\ell
\bigl(N^{2(g-\ell)}-N\bigr)\\
&+(N-1)c_g,
\end{align*}
where $c_\ell$ is the coefficient of $z^{2\ell}$ in the expansion of $(z/\sin z)^{2g}$; see Corollary~\ref{cor:verlinde} and Remark \ref{rmk:coefN}.

\medskip

We also develop more specific approaches tailored to two important families of twisted sums:
\[
\sum_w\chi_\Gamma(w)\frac1{\operatorname{sn}^{2g}(w)}
\qquad\text{and}\qquad
\sum_w\chi_\Gamma(w)\frac{\operatorname{cs}(w)}{\operatorname{sn}^{2g}(w)},
\]
where the sums are taken over suitable quotients of lattices.

The motivation for considering these two families of sums comes in part from the work of  Friedli, Karlsson, M\"uller and of Xie, Zhao, and Zhao, who established identities relating finite trigonometric sums arising from spectral zeta functions of cycle graphs to special values of the Riemann zeta function and Dirichlet $L$-functions. Their results reveal a connection between finite spectral zeta functions and classical zeta and $L$-functions. We aim to develop elliptic analogues of these identities. More specifically, we develop approaches tailored to the following two families of twisted sums:

\smallskip

We first consider the twisted sums involving $\operatorname{sn}^{-2g}$ in Section~\ref{sec:chisn}. Although these sums can, in principle, be treated using our general summation theorem, we adopt a more direct approach to obtain the following identity:
\begin{equation}\label{eq:sng2}
\begin{split}
\sum_{w\in(L/\Lambda^\vee)\setminus\{0\}}
\frac{\chi_\Gamma(w)}{\operatorname{sn}^{2g}(w)}
&=
\sum_{\ell=0}^{g-1}
c_{g-\ell-1}^{(g)}
G_{2\ell+2}(L,\chi_L).
\end{split}
\end{equation}
Here we use the twisted Eisenstein sums
\begin{align*}
G_2(L,\chi_L)
&:=\lim_{s\to0^+}
\sum_{w\in L}
\frac{\chi_L(w)}{w^2|w|^{2s}},\\
G_k(L,\chi_L)
&:=\lim_{s\to0^+}
\sum_{w\in L}
\frac{\chi_L(w)}{w^{2k}},
\qquad k\geq2.
\end{align*}
We establish identity~\eqref{eq:sng2} in Theorem~\ref{thm:sn1}. It may be viewed as an elliptic analogue of the identities obtained in \cite{karlsson2025discrete,friedlikarlsson2017,xie2024}. Moreover, its trigonometric degeneration yields the second formula of \cite[Theorem~A]{xie2024}; see~\eqref{eq:degXie}.

\bigskip

To obtain an identity  analogous to~\eqref{eq:sng2}, we introduce the following twisted Kronecker function:
\[
\mathscr{K}^L(z,\varphi,\widetilde{\chi}_L)
:=\sum_{w\in L}
\widetilde{\chi}_L(w)
\frac{\mathrm{e}\bigl(\Pi_L(\varphi,w)\bigr)}{z+w},
\]
where $L\supset\Omega':=\Z(2K)+\Z(2iK')$ is a lattice such that $2iK'\notin L$,  $\Omega:=\Z(2K)+\Z(4iK')$, $\widetilde{\chi}_L(w)
:=\chi_L(w)\,\mathrm{e}\bigl(\Pi_L(w,\varphi)\bigr),
$ where $\widetilde{\chi}_L$ is $\Omega$-periodic function. 
Let $L$ be a lattice in $\C$ containing $\Omega'$ such that $2iK'\notin L$, and let
$\chi_L$ be a periodic function on $L$ modulo $\Omega$.
Then, 
\[
\sum_{w\in L/\Omega'}
\chi_L(w)\frac{\mathrm{cs}(w)}{\sn^{2g}(w)}
=
\sum_{k=0}^g\frac{c_{g,k}}{(2k)!}
\frac{\partial^{2k}}{\partial z^{2k}}\mathscr{K}^L
\left(0,\frac{\omega_2}{2n},\tilde \chi_L\right).
\]

where $c_{g,k}$ denote the coefficients of Laurent expansion of $\cs(z)/\sn^{2g}(z)$ at $z=0$,
see Corollary \ref{cor:cssnchi}.

In the trigonometric limit these identities recover sums of the form
\[
2\sum_{k=0}^{g}
c_k\Bigl(\frac{N}{\pi}\Bigr)^{2k+1}
L(2k+1,\chi),
\]
where the $c_k$ are explicit constants and $L(s,\chi)$ denotes the Dirichlet $L$-function associated with an odd Dirichlet character $\chi$ modulo $N$.

\bigskip

\noindent\textbf{Acknowledgments.} 
 I would like to thank Professors Anders Karlsson and Yongqiang Zhao for their helpful comments and for bringing relevant literature to my attention. AI tools were used for translation and assistance with drafting and editing the text.

\section{Periodic functions on lattice quotients}\label{par:periodicchi}

Let $\Gamma\subset \C$ be a lattice, and let $\{\omega_1,\omega_2\}$ be a $\Z$-basis of $\Gamma$ such that 
$\Im(\omega_1/\omega_2)>0$. Set $\tau=\omega_1/\omega_2$. We define a bilinear pairing
\[
{\Pi_{\Gamma}}:\C\times\C \longrightarrow \R,\qquad 
{\Pi_{\Gamma}}(z,\vf)=\frac{z\overline{\vf}-\vf\overline{z}}{\omega_2\overline{\omega}_1-\omega_1 \overline{\omega}_2},
\]
This definition is independent of the choice of the $\Z$-basis of $\Gamma$. If $z=a\omega_2+b\omega_1$ and $\vf=c\omega_2+d\omega_1$ with $a,b,c,d\in\Z$, then
\[
{\Pi_{\Gamma}}(z,\vf)=ad-bc.
\]
From which it follows easily ${\Pi_{\Gamma}}(\Gamma,\Gamma)\subset \Z$, and ${\Pi_{\Gamma}}$ is non-degenerate. 
\medskip

Let $\Lambda \supset \Gamma$ be a lattice of index $n=[\Lambda:\Gamma]$. Then
\begin{equation}\label{EL}
\Pi_\Lambda(z,\vf)=n\,{\Pi_{\Gamma}}(z,\vf).
\end{equation}
and 
\begin{equation}\label{Etau}
\Pi_{\Gamma_\tau}(\frac{z}{\omega_2},\frac{\varphi}{\omega_2})=\Pi_\Gamma(z,\varphi).
\end{equation}
where  we have set $ 
{\Gamma_\tau}=\Z+\tau \Z, $ associated with  $
\Gamma=\Z \omega_1+\Z \omega_2$ with $
\tau=\frac{\omega_1}{\omega_2}$.

\smallskip


 Let $f$ and $f'$ be two  positive integers, and define
\[
\Lambda=\mathbb{Z}\frac{\omega_1}{f'}+\mathbb{Z}\frac{\omega_2}{f}.
\]

Let $\Lambda^\vee$ (resp. $\Gamma^\vee$) denote the dual lattice of $\Lambda$ (resp. $\Gamma$) with respect to the  form ${\Pi_{\Gamma}}$, i.e.
\[
\Lambda^\vee=\{w\in \Lambda\otimes_{\mathbb{Z}} \mathbb{Q} \mid {\Pi_{\Gamma}}(w,w')\in \mathbb{Z},\ \forall w'\in \Lambda\}.
\]
A direct computation shows that
\[
\Lambda^\vee=\mathbb{Z} f\,\omega_1+\mathbb{Z} f'\,\omega_2 = ff'\,\Lambda,
\quad \text{and} \quad \Gamma^\vee=\Gamma.
\]
In particular, $\Lambda^\vee \subset \Gamma$.

Associated to the choice of $\omega_1,\omega_2$, we define two $\mathbb{R}$-linear maps $v_{\omega_1,\omega_2}$ and $\kappa_{\omega_1,\omega_2}$ on $\mathbb{C}$ by
\[
v_{\omega_1,\omega_2} : \mathbb{C} \to \mathbb{C}, \quad x\omega_1 + y\omega_2 \mapsto \frac{x}{f}\,\omega_1 + \frac{y}{f'}\,\omega_2,
\]
and
\[
\kappa_{\omega_1,\omega_2} : \mathbb{C} \to \mathbb{C}, \quad x\omega_1 + y\omega_2 \mapsto y\omega_1 + x\omega_2,
\]
for all $x,y \in \mathbb{R}$. When the basis is fixed, we simply write $v$ and $\kappa$.

\begin{proposition}\label{eq:kov}
The map $\kappa \circ v$ induces an isomorphism of $\mathbb{Z}$-modules
\[
\kappa \circ v : {\Gamma/\Lambda^\vee} \xrightarrow{\sim} \Lambda/\Gamma.
\]

\end{proposition}

\begin{proof}
For $\rho = m\omega_1 + n\omega_2 \in \Gamma$, one has
\[
(\kappa \circ v)(\rho)
= \kappa\!\left(\frac{m}{f}\omega_1 + \frac{n}{f'}\omega_2\right)
= \frac{n}{f'}\omega_1 + \frac{m}{f}\omega_2,
\]
which defines a homomorphism
\[
{\Gamma/\Lambda^\vee} \longrightarrow \Lambda/\Gamma.
\]
It is immediate that this map is bijective, hence an isomorphism of $\mathbb{Z}$-modules.
\end{proof}
The following is useful for the calculations below: 
\[
{\Pi_{\Gamma}}(w,\kappa \circ v(\rho))
= \frac{an}{f'} - \frac{mb}{f}
\]
for every $\rho = m\omega_1 + n\omega_2$ and $w = b\omega_1 + a\omega_2$. 

\bigskip

We introduce the notion of periodic functions on $\Gamma$ modulo $\Lambda^\vee$; which we identify with the set of maps
\[
\eta: \Gamma/\Lambda^\vee\to \C.
\]
To a periodic map modulo $\Lambda^\vee$, we associate 
\[
G(w,\eta)=\sum_{\rho \in (\Gamma/\Lambda^\vee)}\eta(\rho)  \e({}{-}{\Pi_\Gamma}((\kappa\circ v)(\rho),w)).
\]
A class of $\eta$ that is interesting for us in this article, are those defined in terms of Dirichlet characters. More precisely,
let $\eta_1$ and $\eta_2$ be two Dirichlet characters modulo $f$ and $f'$ respectively. We define 
\[
\eta: \Gamma/\Lambda^\vee\to \C,
\]
as follows:
 for $a_1,a_2\in\Z$,
 \[\eta(a_1\omega_1+a_2\omega_2\mod \Lambda^\vee):=\eta_1(a_1) \eta_2(a_2),\]
clearly this map is well defined. By abuse of notation, we write
\[
\eta=\eta_1\eta_2.
\]

In the rest of this article, $\eta$ is associated with two Dirichlet characters as above.
In this situation,  for every  $w=a\omega_2+b\omega_1$ with $a,b\in \Z$,
\begin{equation}\label{eq:Gauss}
G(w,\eta)=\sum_{\substack{1\leq m\leq f \\
1\leq n\leq f' }} \eta_1(m) \eta_2(n) \e(2\pi i(-\frac{m}{f}b+\frac{n}{f'}a))=G(-b,\eta_1) G(a,\eta_2),
\end{equation}
where $G(-b,\eta_1)$ and $ G(a,\eta_2)$ are the usual Gauss sums. 

\bigskip

Let $\chi$ and $\chi'$ be Dirichlet characters modulo $f$ and $f'$, respectively. We define two periodic functions
\[
\chi_{\Gamma,(\omega_1,\omega_2)}, \ \chi'_{\Gamma,(\omega_1,\omega_2)} : \Gamma \to \mathbb{C}
\]
by
\[
{\chi_\Gamma}(x\omega_1 + y\omega_2)=\chi(x), \qquad
{\chi'_\Gamma}(x\omega_1 + y\omega_2)=\chi'(y), \quad
\text{for all } x,y\in \mathbb{Z}.
\]
When the basis is fixed, we simply write ${\chi_\Gamma}$ and ${\chi'_\Gamma}$.

By construction, ${\chi_\Gamma}$ and ${\chi'_\Gamma}$ are periodic modulo $\Lambda^\vee$ and satisfy
\begin{equation}\label{eq:chipro}
{\chi_\Gamma}(\alpha w)=\chi(\alpha){\chi_\Gamma}(w), \qquad \alpha\in \mathbb{Z},\ w\in \Gamma.
\end{equation}
 yielding well-defined $\Lambda^\vee$-periodic functions
\[
{\chi_\Gamma},\ {\chi'_\Gamma} : {\Gamma/\Lambda^\vee} \to \mathbb{C}.
\]

Transporting ${\chi_\Gamma}$ via the isomorphism $\kappa \circ v$, we define a periodic function on $\Lambda/\Gamma$ by
\begin{equation}\label{def:chi-lambda}
\chi_\Lambda(w) := {\chi_\Gamma}\bigl((\kappa \circ v)^{-1}(w)\bigr), \qquad w \in \Lambda/\Gamma.
\end{equation}

For any $w \in {\Gamma/\Lambda^\vee}$, write $
w = a\omega_2 + b\omega_1$
and follows, from \eqref{eq:Gauss}:
\[
G(w,{\chi_\Gamma}) = 
G(-b,\chi) \qquad \text{and}\qquad
G(w,{\chi'_\Gamma}) 
=G(a,\chi'),
\]

and 
 $
G(x,\chi) := \sum_{m=1}^{f} \chi(m) \, e^{2\pi i x m / f}
$
is the usual Gauss sum. We refer to them as  Gauss sums attached to characters on $\Gamma$.

\medskip

From \eqref{eq:Gauss}, we infer easily the following properties:
\begin{itemize}
\item
    \[
{G(w,{\chi_\Gamma})}=0\quad \text{for all }w\in \Lambda^\vee,
    \]
    if $\chi$ is not principal.

    \item 
    \[
    \overline{G(w,{\chi_\Gamma})} 
    = G(-w,\overline{{\chi_\Gamma}})
    \]
    \item 
    \[
    \overline{G(w,{\chi'_\Gamma})} = G(-a,\overline{\chi'}) = G(-w,\overline{{\chi'_\Gamma}}).
    \]

\end{itemize}

\begin{proposition}\label{thm:ortho} 
Let $\chi$ and $\chi'$ be two Dirichlet characters modulo $f$ and $f'$ respectively.
 \begin{enumerate}
 \item 
 
Let $w,w'\in {\Gamma/\Lambda^\vee}$. Then
\[
\sum_{\chi} G(w,{\chi_\Gamma})\, \overline{G(w',{\chi_\Gamma})} =
\begin{cases} 
0 & \text{if } w \neq w' \mod f\omega_1\Z,\\
f \varphi(f) & \text{if } w = w'\mod f\omega_1\Z,
\end{cases}
\]
where the sum ranges over all $\varphi(f)$ Dirichlet characters $\chi$ modulo $f$.

\item  There exists $w \in {\Gamma/\Lambda^\vee}$ such that
\[
G(w,{\chi_\Gamma})\, G(w,{\chi'_\Gamma}) \neq 0.
\]

\end{enumerate}

\end{proposition}

\begin{proof}

\begin{enumerate}

\item
Write $
w = a\omega_2 + b\omega_1 $ and $ w' = a'\omega_2 + b'\omega_1.
$
Using the standard orthogonality of Dirichlet characters modulo $f$, see  \cite[Theorem 6.16]{Apostol}, we obtain
\begin{align*}
\sum_{\chi} G(w,{\chi_\Gamma})\, \overline{G(w',{\chi_\Gamma})}
&= \varphi(f) \sum_{m=1}^{f} e^{2\pi i m (b' - b) / f}.
\end{align*}

Hence
\[
\sum_{\chi} G(w,{\chi_\Gamma})\, \overline{G(w',{\chi_\Gamma})} =
\begin{cases} 
0 & \text{if } b \not\equiv b' \pmod f,\\
f \varphi(f) & \text{if } b \equiv b' \pmod f.
\end{cases}
\]

\medskip

\item 
It suffices to show that
\[
\sum_{w \in {\Gamma/\Lambda^\vee}} \bigl| G(w,{\chi_\Gamma})\, G(w,{\chi'_\Gamma}) \bigr|^2 \neq 0.
\]

Write $w = a\omega_2 + b\omega_1$ with $1 \le a \le f', 1 \le b \le f$. Then
\begin{align*}
\sum_{w \in {\Gamma/\Lambda^\vee}} &\bigl| G(w,{\chi_\Gamma})\,  G(w,{\chi'_\Gamma}) \bigr|^2
= \sum_{1 \le b \le f} \sum_{1 \le a \le f'} 
\Biggl| \sum_{m=1}^{f} \chi(m) e^{-2\pi i m b / f} 
       \sum_{n=1}^{f'} \chi'(n) e^{2\pi i n a / f'} \Biggr|^2 \\
&= \sum_{1 \le b \le f} \sum_{1 \le a \le f'} 
\sum_{m_1,m_2=1}^{f} \sum_{n_1,n_2=1}^{f'} 
\chi(m_1) \overline{\chi(m_2)} \chi'(n_1) \overline{\chi'(n_2)} 
e^{-2\pi i (m_1 - m_2) b / f} e^{2\pi i (n_1 - n_2) a / f'}.
\end{align*}

Summing the geometric series over $a$ and $b$ gives zero unless $n_1 = n_2$ and $m_1 = m_2$. Hence,
\[
\sum_{w \in {\Gamma/\Lambda^\vee}} \bigl| G(w,{\chi_\Gamma})\, G(w,{\chi'_\Gamma}) \bigr|^2 = ff'\varphi(f) \varphi(f') \neq 0,
\]
which proves the lemma.
\end{enumerate}
\end{proof}

\begin{lemma}\label{claim1}
Let $\chi$ and $\chi'$ be Dirichlet characters modulo $f$ and $f'$, respectively. With the notation above, for any $w \in \Gamma$,
\[
\sum_{\rho \in {\Gamma/\Lambda^\vee} \setminus \{0\}} {\chi_\Gamma}(\rho)\, {\chi'_\Gamma}(\rho)\, e\bigl(-{\Pi_{\Gamma}}(\kappa\circ v(\rho), w)\bigr)
= G(w,{\chi_\Gamma})\, G(w,{\chi'_\Gamma}).
\]

If moreover $\chi$ and $\chi'$ are primitive, then
\[
\sum_{\rho \in {\Gamma/\Lambda^\vee} \setminus \{0\}} {\chi_\Gamma}(\rho)\, {\chi'_\Gamma}(\rho)\, e\bigl(-{\Pi_{\Gamma}}(\kappa\circ v(\rho), w)\bigr)
= \chi(-1)\, \overline{{\chi_\Gamma(w)}}\, \overline{\chi_\Gamma'(w)}\, G_\chi\, G_{\chi'}.
\]
where by definition $G_\chi$ is the Gauss sum $G(1,\chi)$.
\end{lemma}

\begin{proof}
Write  $
w = a\omega_2 + b\omega_1$ and $ 
\rho = n\omega_2 + m\omega_1$.
Hence, using the definitions of ${\chi_\Gamma}$ and ${\chi'_\Gamma}$,
\begin{align*}
\sum_{\rho \in {\Gamma/\Lambda^\vee} \setminus \{0\}}  {\chi_\Gamma}(\rho)\, {\chi'_\Gamma}(\rho)\, e\bigl(-{\Pi_{\Gamma}}(\kappa \circ v(\rho), w)\bigr) 
&= G(w,{\chi_\Gamma})\, G(w,{\chi'_\Gamma}).
\end{align*}

If $\chi$ and $\chi'$ are primitive, by standard properties of Gauss sums \cite[Theorem 8.9, p. 165]{Apostol},  and since

\[
\sum_{\rho \in {\Gamma/\Lambda^\vee} \setminus \{0\}} {\chi_\Gamma}(\rho)\, {\chi'_\Gamma}(\rho)\, e\bigl(-{\Pi_{\Gamma}}(\kappa \circ v(\rho), w)\bigr) 
= G(-b,\chi) G(a,\chi')\\
\]

 this simplifies to
\[
\begin{split}
\sum_{\rho \in {\Gamma/\Lambda^\vee} \setminus \{0\}} {\chi_\Gamma}(\rho)\, {\chi'_\Gamma}(\rho)\, e\bigl(-{\Pi_{\Gamma}}(\kappa \circ v(\rho), w)\bigr)
=&\overline{\chi}(-b) \overline{\chi'}(a)G(1,\chi)G(1,\chi')  \\
=& \chi(-1)\, \overline{{\chi_\Gamma(w)}}\, \overline{\chi_\Gamma'(w)}\, G_\chi\, G_{\chi'}
\end{split}
\]

This argument also covers the degenerate cases $f=1$ or $f'=1$.
\end{proof}

\section{Twisted Kronecker series}\label{BasicKroneckerSeries}

We begin by recalling some basic facts about Kronecker-Eisenstein series. The main reference is \cite{Weil}. For $x\in \R$, let $\mathbf{e}(x)=\exp(2\pi i x)$. Let $\Gamma$ be as in Section~\ref{par:periodicchi}. We recall two Eisenstein series. \[
E_1(z;\omega_1,\omega_2):=\sum_{\nu\in \Z} \left( \sum_{\mu\in \Z} \frac{1}{z+\mu \omega_1+\nu \omega_2}\right),
\;
E_1^\ast(z;\Gamma)
=E_1(z;\omega_1,\omega_2)+\frac{1}{a(\Gamma)}\left( \frac{\overline{\omega_1}}{\omega_1} z-\overline{z} \right),
\]
where $a(\Gamma)= \frac{\omega_1\overline{\omega}_2-\omega_2 \overline{\omega}_1}{2\pi i}$
The series $E_1(z;\omega_1,\omega_2)$ is holomorphic for $z\in \C\setminus \Gamma$, but depends on the choice of the $\Z$-basis $(\omega_1,\omega_2)$. The modified series $E_1^\ast(z;\Gamma)$ is independent of this choice, and it  is periodic with periods $\Gamma$, but non holomorphic at $z$. 

\medskip

Let $a$ be a nonnegative integer. The Kronecker series are defined by
\[
K_a^{\Gamma}(z,\varphi,s)
=
\sum_{w\in\Gamma}^{\ast}
\frac{\overline{z+w}^{\,a}}{|z+w|^{2s}}\,
\mathbf e\!\bigl(\Pi_{\Gamma}(\varphi,w)\bigr),
\]
where the asterisk indicates that the term corresponding to $w=-z$ is omitted whenever $z\in\Gamma$. The series converges absolutely for
$\operatorname{Re}(s)>\frac{a}{2}+1$ and admits a meromorphic continuation to the whole complex plane. It may have simple poles at $s=0$, when $a=0$ and $z\in\Gamma$, and at $s=1$, when $a=0$ and $\varphi\in\Gamma$; see \cite[Chap.~VII, pp.~78--80]{Weil}.

\medskip

 We compare
$K_a^{\Gamma}$, and  $K_a^{{\Gamma_\tau}}$.
We have 
\begin{equation}\label{eq:303_1}
K_a^{\Gamma}(z,\vf,s)
=\overline{\omega_2}^a\, |\omega_2|^{-2s}\,
K_a^{{\Gamma_\tau}}\!\left(\tfrac{z}{\omega_2}, \tfrac{\vf}{\omega_2}, s\right).
\end{equation}
which follows essentially from  \eqref{Etau}.

\medskip

Following \cite[Chap.~VIII, p.~71]{Weil} (see also \cite{ZagierJacobi}), we consider
\[
F_\tau(u,v)
=\frac{\theta_\tau'(0)\,\theta_\tau(u+v)}{\theta_\tau(u)\,\theta_\tau(v)},
\]
where
$
\theta_\tau(u)
=\sum_{n\in \Z} (-1)^n q^{\frac{1}{2}(n+\frac{1}{2})^2}
e^{(n+\frac{1}{2})u},
\; q=e^{2\pi i \tau},
$
is the Jacobi theta function. Fundamental properties of $F_\tau$, including analytic continuation, Fourier expansion, Laurent expansion, and the description of its poles and zeros, are detailed in \cite[pp.~455--456]{ZagierJacobi}. In particular, $F_\tau$ is a two-variable meromorphic Jacobi form of weight $1$, see \cite{Katayama1978}, and also \cite{ZagierJacobi} .

\medskip

We consider Kronecker's function associated with $L$:
\[
 \mathscr{K}^{\Gamma}(z,\vf)
=\frac{2\pi i }{\omega_2}\exp\!\left(-\frac{u\Re(v)}{2\pi \Im(\tau)} \right)
F_\tau(u,v),
\]
where $
u=\frac{2\pi i}{\omega_2} z, \;
v=\frac{2\pi i}{\omega_2} \vf.$    This function is extensively investigated by  Kronecker.  
\smallskip

For fixed $\varphi\notin\Gamma$, the function $z\mapsto
\mathscr{K}^{\Gamma}(z,\varphi)$ is meromorphic and satisfies the
following transformation law:
\begin{equation}\label{tr}
\mathscr{K}^{\Gamma}(z+\rho,\varphi)
=
\mathbf{e}\!\bigl(\Pi_{\Gamma}(\rho,\varphi)\bigr)\,
\mathscr{K}^{\Gamma}(z,\varphi),
\quad \text{for all }\rho\in\Gamma.
\end{equation}
Since this identity plays an important role in the sequel, we recall
its proof. First, observe that $
-\frac{x\Re(\varphi)}{2\pi\Im\tau}
=
\frac{2\pi i z}{\omega_2}\,
\frac{1}{\Im\tau}\,
\Im\!\left(\frac{\varphi}{\omega_2}\right).
$
It follows that
\[
\begin{aligned}
\mathscr{K}^{\Gamma}(z+\rho,\varphi)
={}&
\frac{2\pi i}{\omega_2}
\exp\!\left(\frac{2\pi i x\rho}{\omega_2}\right)
\exp\!\left(\frac{2\pi i xz}{\omega_2}\right)\\
&\qquad\qquad\times
F\!\left(
2\pi i\left(\frac{z}{\omega_2}+\frac{\rho}{\omega_2}\right),
2\pi i\frac{\varphi}{\omega_2}
\right).
\end{aligned}
\]
Writing $
\frac{\rho}{\omega_2}=n\tau+s $ with $
n,s\in\mathbb Z,
$
we may apply \cite[(v) of Theorem, p.~455]{ZagierJacobi} to obtain
\[
\begin{aligned}
\mathscr{K}^{\Gamma}(z+\rho,\varphi)
={}&
\frac{2\pi i}{\omega_2}
\exp\!\left(\frac{2\pi i x\rho}{\omega_2}\right)
\exp\!\left(\frac{2\pi i xz}{\omega_2}\right)
\exp\!\left(-\frac{2\pi i n\varphi}{\omega_2}\right)\\
&\qquad\qquad\times
F\!\left(2\pi i\frac{z}{\omega_2},
2\pi i\frac{\varphi}{\omega_2}\right)\\
={}&
\exp\!\left(
2\pi i\left(
\frac{x\rho}{\omega_2}-\frac{n\varphi}{\omega_2}
\right)\right)
\mathscr{K}^{\Gamma}(z,\varphi).
\end{aligned}
\]
Finally, since
\[
\Pi_{\Gamma}(\rho,\varphi)
=
\Pi_{\Gamma}(n\omega_1+s\omega_2,
x\omega_1+y\omega_2)
=
xs-ny,
\]
the desired transformation law follows.

\medskip

The functions $\mathscr{K}^{\Gamma}(z,\vf)$, the Kronecker--Eisenstein series $K_1^\Gamma(z,\vf,1)$, and the series
\[
\sum_{\omega\in L}' \frac{\mathbf{e}\!\big({\Pi_{\Gamma}}(\vf,\omega)\big)}{z+\omega}
\]
are related by the identity
\begin{equation}\label{Kronecker}
\mathscr{K}^{\Gamma}(z,\vf)
=\sum_{\omega\in L}^e \frac{\mathbf{e}\!\big({\Pi_{\Gamma}}(\vf,\omega)\big)}{z+\omega}
=K_1^\Gamma(z,\vf,1),
\end{equation}
where ${}^e$ denotes Eisenstein summation, 
provided that $\vf\notin \Gamma$; see \cite[Chap.~VIII]{Weil} and \cite[Theorem~K]{Katayama1978}.  
 $\mathscr{K}^{\Gamma}(z,\vf)$ admits a Laurent expansion at $z=0$:
\[
z\,\mathscr{K}^{\Gamma}(z,\vf)
=\sum_{j=0}^\infty \frac{S_j(\Gamma,\vf)}{j!}\, z^j.
\]
Expanding $\sum_{\omega\in L}^e {\mathbf{e}\!\big({\Pi_{\Gamma}}(\vf,\omega)\big)}/(z+\omega)
$,
\[
S_j(\Gamma,\vf)
=(-1)^{j-1} j!
\sum_{w\in \Gamma}' \frac{\mathbf{e}\!\big({\Pi_{\Gamma}}(\vf,w)\big)}{w^j},
\]
see also \cite[p.~162]{Katayama1978}, or \cite[(iv) p. 456]{ZagierJacobi}. The quantities $S_j(\Gamma,\vf)$ are closely related to the normalized Herglotz--Hurwitz functions introduced by Katayama, and may be viewed as elliptic analogues of the Bernoulli polynomials:
\[
B_j(a)
=-j!\sum_{k\in \Z\setminus\{0\}} \frac{e^{2\pi i k a}}{(2\pi i k)^j},
\qquad 0<a<1,
\]
see \cite[pp.~160-162]{Katayama1978}.

\subsection{Twisted Kronecker-Eisenstein series}\label{sec:TKES}

Let $a \ge 0$. We define a twisted analogue of the Kronecker-Eisenstein series by
\[
K_a^{\Gamma}(z,\varphi,\chi,\chi',s) := \sum_{\substack{w \in \Gamma \\ w \neq -z \text{ if } z \in \Gamma}} 
{\chi_\Gamma}(w)\, {\chi'_\Gamma}(w)\, \frac{\overline{(z+w)}^a}{|z+w|^{2s}} \, e\bigl({\Pi_{\Gamma}}(\varphi,w)\bigr),
\]
where the sum runs over all $w \in \Gamma$ except $w=-z$ if $z\in \Gamma$.  
If $\chi$ and $\chi'$ are Dirichlet characters modulo $1$, this recovers the usual series $K_a$ for $\Re(s)\gg 1$.

\medskip

For $\Re(s)$ sufficiently large and arbitrary $a$, we decompose the sum over $\Gamma$ into cosets modulo $\Lambda^\vee$, obtaining
\begin{equation}\label{eq:decomposition}
K_a^{\Gamma}(z,\varphi,\chi,\chi',s)
= \sum_{\rho \in ({\Gamma/\Lambda^\vee})
} 
{\chi_\Gamma}(\rho)\, {\chi'_\Gamma}(\rho)\, \e\bigl({\Pi_{\Gamma}}(\varphi,\rho)\bigr)\,
K_a^{\Lambda^\vee}(z+\rho, ff'\varphi, s),
\end{equation}
since ${\Pi_{\Gamma}} = ff'\, \Pi_{\Lambda^\vee}$ (see \eqref{EL}). This   implies that $K_a^{\Gamma}(z,\varphi,\chi,\chi',s)$ admits a meromorphic continuation to $\mathbb{C}$ which is regular at $s=1$ when $a=1$.

We define the twisted Eisenstein summation by
\[
\sum_{w \in \Gamma} \frac{{\chi_\Gamma}(w)\, {\chi'_\Gamma}(w)}{z+w} := 
K_1^\Gamma(z,0,\chi,\chi',1).
\]
where $K_1^\Gamma(z,0,\chi,\chi',1)$ denotes the value of 
the meromorphic continuation of 
$K_1^\Gamma(z,0,\chi,\chi',s)$ at $s=1$.

Next we establish a twisted analogue of Kronecker's identity \eqref{Kronecker} for our twisted Kronecker-Eisenstein series:
\begin{theorem}[A twisted Kronecker's identity]\label{prop:sumchi-E} 
Let $\chi$ and $\chi'$ be two Dirichlet characters modulo $f$ and $f'$ respectively, which we assume moreover  not both principal. 
 Then

\[
\sum_{w \in \Gamma} \frac{{\chi_\Gamma}(w)\, {\chi'_\Gamma}(w)}{z+w}=\sum_{\rho\in \Gamma/\Lambda^\vee} 
{\chi_\Gamma}(\rho){\chi_\Gamma}'(\rho) E_1^\ast(z+\rho,\Lambda^\vee)
= K_1^\Gamma(0,z,\chi,\chi',1)
\]

where we have set 
$
K_1^\Gamma(0,z,\chi,\chi',1):=\lim_{\substack{x \to 0 \\ x \notin {\Gamma}}} \left(K_1^{\Gamma}(x,z,\chi,\chi',1)- \frac{\chi_\Gamma(0)\chi_\Gamma'(0)}{x}\right)$. In particular,
\[
\sum_{w \in \Gamma} \frac{{\chi_\Gamma}(w)\, {\chi'_\Gamma}(w)}{w} =
\sum_{\rho \in {\Gamma/\Lambda^\vee}} {\chi_\Gamma}(\rho)\, {\chi'_\Gamma}(\rho)\, E_1^\ast(\rho, \Lambda^\vee).
\]
\end{theorem}

\begin{proof} 

Let $\Gamma=\Z \omega_1+\Z\omega_2$ as before.  From  \eqref{eq:303_1}, we obtain
\[
K_1^\Gamma(z,0,1)
= \frac{1}{\omega_2} K_1^{{\Gamma_\tau}}\!\left(\tfrac{z}{\omega_2}, 0, 1\right),
\quad
K_1^\Gamma(0,z,1)
= \frac{1}{\omega_2} K_1^{{\Gamma_\tau}}\!\left(0, \tfrac{z}{\omega_2}, 1\right).
\]
where   ${\Gamma_\tau} = \Z + \Z\tau$ and 
\[
K_1^{{\Gamma}}(0,z,1) := \lim_{\substack{x \to 0 \\ x \notin {\Gamma}}} K_1^{{\Gamma}}(x,z,1) - \frac{1}{x},\quad 
K_1^{{\Gamma_\tau}}(0,z,1) := \lim_{\substack{x \to 0 \\ x \notin {\Gamma_\tau}}} K_1^{{\Gamma_\tau}}(x,z,1) - \frac{1}{x},
\]

It is known that $
E_1^\ast(z,{\Gamma_\tau}) = K_1^{{\Gamma_\tau}}(z,0,1) = K_1^{{\Gamma_\tau}}(0,z,1),$
see \cite[p.~81]{Weil}.
 Hence
\begin{equation}\label{eq:Weil_1}
E_1^\ast(z,{\Gamma}) = K_1^\Gamma(z,0,1) = K_1^\Gamma(0,z,1).
\end{equation}

From \eqref{eq:decomposition}, 
\[
 K_1^\Gamma(z,0,\chi,\chi',1)
= \sum_{\rho \in ({\Gamma/\Lambda^\vee})
} 
{\chi_\Gamma}(\rho)\, {\chi'_\Gamma}(\rho)\,
K_1^{\Lambda^\vee}(z+\rho,0,1)\]
Using  \eqref{eq:Weil_1} gives 
\[
K_1^\Gamma(z,0,\chi,\chi',1)
= \sum_{\rho \in ({\Gamma/\Lambda^\vee})
} 
{\chi_\Gamma}(\rho)\, {\chi'_\Gamma}(\rho)\,
E_1^{\ast}(z+\rho,\Lambda^\vee)=
 \sum_{\rho \in ({\Gamma/\Lambda^\vee})
 } 
{\chi_\Gamma}(\rho)\, {\chi'_\Gamma}(\rho)\,
K_1^{\Lambda^\vee}(0, z+\rho,1)
\]
The last term is equal to 
\[
\lim_{\substack{x \to 0 \\ x \notin {\Gamma}}}  \left(
\sum_{\rho \in ({\Gamma/\Lambda^\vee})
} 
{\chi_\Gamma}(\rho)\, {\chi'_\Gamma}(\rho)\,
K_1^{\Lambda^\vee}(x, z+\rho,1)-\frac{1}{x}\sum_{\rho \in ({\Gamma/\Lambda^\vee})
} 
{\chi_\Gamma}(\rho)\, {\chi'_\Gamma}(\rho)\right)
\]
It is then enough to note the following obvious equation $\sum_{\rho \in ({\Gamma/\Lambda^\vee})
} 
{\chi_\Gamma}(\rho)\, {\chi'_\Gamma}(\rho)=\chi_\Gamma(0)\chi_\Gamma'(0)$, because at least one of the characters is non principal.

Hence
\[
K_1^\Gamma(z,0,\chi,\chi',1)
= \sum_{\rho \in ({\Gamma/\Lambda^\vee})
} 
{\chi_\Gamma}(\rho)\, {\chi'_\Gamma}(\rho)\,
E_1^{\ast}(z+\rho,\Lambda^\vee)=K_1^\Gamma(0,z,\chi,\chi',1)\;.
\]

The following equation follows from the previous one by takeing $z=0$:
\[
\sum_{w \in \Gamma} \frac{{\chi_\Gamma}(w)\, {\chi'_\Gamma}(w)}{w} =
\sum_{\rho \in {\Gamma/\Lambda^\vee}} {\chi_\Gamma}(\rho)\, {\chi'_\Gamma}(\rho)\, E_1^\ast(\rho, \Lambda^\vee).
\]
\end{proof}

\begin{definition} Let $\chi$ and $\chi'$ be two Dirichlet characters not both principal. 
We define
\[
\mathfrak{G}_1(z,\chi,\chi'; \Lambda, \Gamma)
:= \sum_{\rho \in ({\Gamma/\Lambda^\vee})\setminus\{0\}}
{\chi_\Gamma}(\rho)\, {\chi'_\Gamma}(\rho)\,
\mathscr{K}^{\Gamma}\bigl(z, (\kappa \circ v)(\rho)\bigr).
\]
When no confusion is possible, we simply write $\mathfrak{G}_1(z,\chi,\chi')$.

\end{definition}

This definition is well posed: indeed, since $(\kappa \circ v)(\Lambda^\vee) = \Gamma$ and
\[
\mathscr{K}^{\Gamma}(z,\varphi + w) = \mathscr{K}^{\Gamma}(z,\varphi) \quad \text{for all } w \in \Gamma,
\]
the summand depends only on the class $\rho \in {\Gamma/\Lambda^\vee}$.

First we prove some important properties of this function:


\begin{theorem}\label{l1}
Let $\chi$ and $\chi'$ be two Dirichlet characters, not both principal, modulo $f$ and $f'$ respectively.  Then $\mathfrak{G}_1(z,\chi,\chi')$ is a nonzero elliptic function with respect to $\Lambda^\vee$. It is holomorphic at $z=0$ and has only simple poles at points $w \in \Gamma \setminus \Lambda^\vee$. Furthermore, for any $w \in \Gamma \setminus \Lambda^\vee$, we have
\[
\mathrm{Res}(\mathfrak{G}_1(z,\chi,\chi'), z=w)
= G(w,{\chi_\Gamma})\, G(w,{\chi'_\Gamma}).
\]
\end{theorem}

\begin{proof}
From the definition,
\[
\mathfrak{G}_1(z,\chi,\chi';\Lambda,\Gamma)
= \sum_{\rho \in ({\Gamma/\Lambda^\vee})\setminus\{0\}}
{\chi_\Gamma}(\rho)\, {\chi'_\Gamma}(\rho)\,
\mathscr{K}^{\Gamma}\bigl(z, (\kappa \circ v)(\rho)\bigr).
\]
Since $\mathscr{K}^{\Gamma}(z,\varphi)$ is meromorphic in $z$ for fixed $\varphi \notin \Gamma$, and recalling that $(\kappa \circ v)(\Lambda^\vee) = \Gamma$,  it follows that $\mathfrak{G}_1(z,\chi,\chi')$ is meromorphic on $\C$ with poles contained in $\Gamma$.

Let $w \in \Lambda^\vee$. Using the transformation property \eqref{tr}, we obtain
\[
\begin{split}
\mathfrak{G}_1(z+w,\chi,\chi')
&= \sum_{\rho} {\chi_\Gamma}(\rho){\chi'_\Gamma}(\rho)
K^{\Gamma}(z+w, (\kappa \circ v)(\rho)) \\
&= \sum_{\rho} {\chi_\Gamma}(\rho){\chi'_\Gamma}(\rho)\,
\e\!\bigl({\Pi_{\Gamma}}(w,(\kappa \circ v)(\rho))\bigr)
K^{\Gamma}(z, (\kappa \circ v)(\rho)) \\
&= \mathfrak{G}_1(z,\chi,\chi'),
\end{split}
\]
since $(\kappa \circ v)(\Gamma/\Lambda^\vee)=\Lambda/\Gamma$ and ${\Pi_{\Gamma}}(\Lambda^\vee,\Lambda)\subset \Z$.
Thus $\mathfrak{G}_1(z,\chi,\chi')$ is elliptic with respect to $\Lambda^\vee$.

\medskip

We study the behavior at $z=0$. Recall the Laurent expansion
\begin{equation}\label{exp}
\mathscr{K}^{\Gamma}(z,\varphi)=\frac{1}{z}+\sum_{k=0}^\infty S_{k+1}(\Gamma;\varphi)\frac{z^k}{(k+1)!},
\end{equation}
where $
S_n(\Gamma;\varphi)=(-1)^{n-1} n! \sum_{w\in \Gamma}' \frac{\e({ {\Pi_{\Gamma}}(\varphi,w)})}{w^n},$
see \cite[Theorem~3]{Katayama1978}.

Note that\[
\sum_{\rho\in ({\Gamma/\Lambda^\vee})\setminus\{0\}} {\chi_\Gamma}(\rho){\chi'_\Gamma}(\rho)=0,
\]
 so the principal part of the Laurent expansion of $\frak{G}_1(z,\chi,\chi')$ cancels, and
$\mathfrak{G}_1(z,\chi,\chi')$, hence it  is holomorphic at $z=0$. So, the Laurent expansion of this function at $z=0$ takes the form:
\begin{equation}\label{eq:G-taylor}
\mathfrak{G}_1(z,\chi,\chi')
= \sum_{j=0}^\infty S_{j+1}(\Gamma;{\chi_\Gamma},{\chi'_\Gamma})\frac{z^j}{(j+1)!},
\end{equation}
where $
S_{j+1}(\Gamma;{\chi_\Gamma},{\chi'_\Gamma})
= \sum_{\rho \in {\Gamma/\Lambda^\vee}}
{\chi_\Gamma}(\rho){\chi'_\Gamma}(\rho)\,
S_{j+1}\bigl(\Gamma;(\kappa \circ v)(\rho)\bigr).
$

\medskip

We now compute the residues. Let $w \in \Gamma\setminus \{0\}$. Then
\[
\begin{split}
\operatorname{Res}\left( \mathfrak{G}_1(z,\chi,\chi'), {z=w}\right)
&= \sum_{\rho \in {\Gamma/\Lambda^\vee}}
{\chi_\Gamma}(\rho){\chi'_\Gamma}(\rho)\,
\operatorname{Res}\left(
K^{\Gamma}(z+w, (\kappa \circ v)(\rho)), z=0\right) \\
&= \sum_{\rho \in {\Gamma/\Lambda^\vee}}
{\chi_\Gamma}(\rho){\chi'_\Gamma}(\rho)\,
\e\!\bigl({\Pi_{\Gamma}}(w,(\kappa \circ v)(\rho))\bigr)
\operatorname{Res}\left(K^{\Gamma}(z,(\kappa \circ v)(\rho)), z=0\right).
\end{split}
\]
Since $\operatorname{Res}\left(\mathscr{K}^{\Gamma}(z,\varphi), {z=0} \right)=1$, we obtain
\[
\operatorname{Res}\left( \mathfrak{G}_1(z,\chi,\chi'), {z=w}\right)
= G(w,{\chi_\Gamma})\, G(w,{\chi'_\Gamma}),
\]
where we have used  Lemma~\ref{claim1}.

\smallskip

 By Proposition~\ref{thm:ortho}, there exists $w \in \Gamma \setminus \Lambda^\vee$ such that this residue is nonzero.  We conclude that $\mathfrak{G}_1(z,\chi,\chi')$ is not identically zero.
\end{proof}

\begin{proposition}  Let $\chi$ and $\chi'$ be two Dirichlet characters modulo $f$ and $f'$, not both principal. 
\[
 \mathfrak{G}_1(0,\chi,\chi')
 =\sum_{w\in \Lambda}' \frac{\chi_\Lambda(w) \chi_\Lambda'(w)} {w}  
\]
where
 we have used definition \eqref{def:chi-lambda}.

If $\chi$ and $\chi'$ have same parity (i.e. $ \chi(-1)\chi'(-1)=1$), then 
\[ \mathfrak{G}_1(0,\chi,\chi')=0.\]

\end{proposition}

\begin{proof}
From \eqref{Kronecker} and 
\eqref{eq:Weil_1} we get 
\[
 \begin{split}
 \mathfrak{G}_1(0,\chi,\chi') =&  \sum_{\rho\in  {}{({\Gamma/\Lambda^\vee})} \setminus\{0\}}{\chi_\Gamma}(\rho){\chi_\Gamma}'(\rho) E_1^\ast(\kappa\circ v(\rho),\Gamma).
  \end{split}
 \]

Using  Proposition \ref{eq:kov},
the previous equation can be written as 
\[
 \mathfrak{G}_1(0,\chi,\chi')= \sum_{w\in  {}{({\Lambda/\Gamma})} \setminus\{0\}}{\chi_\Lambda}(w){\chi_\Lambda}'(w) E_1^\ast(w,\Gamma)  
 \] 

Now we consider $K_1^{\Lambda}(z,\varphi, \chi,\chi',s) $ is place of $K_1^{\Gamma}(z,0, \chi,\chi'.s) $ in the beginning  of Section \ref{sec:TKES}, more precisely
\[
K_a^{\Lambda}(z,\varphi,\chi,\chi',s) := \sum_{\substack{w \in \Lambda \\ w \neq -z \text{ if } z \in \Lambda}} 
{\chi_\Lambda}(w)\, {\chi'_\Lambda}(w)\, \frac{\overline{(z+w)}^a}{|z+w|^{2s}} \, e\bigl({\Pi_{\Lambda}}(\varphi,w)\bigr).
\]
Define 
\[
\sum_{w\in \Lambda}' \frac{\chi_\Lambda(w) \chi_\Lambda'(w)} {w} := \lim_{s\to 0} K_1^{\Lambda}(z,0, \chi,\chi',s+1) 
\]
Then the proof of 
Theorem  \ref{prop:sumchi-E} can be adapted to this twisted Kronecker-Eisenstein series,
to get 
\[
\sum_{w\in  {}{({\Lambda/\Gamma})} \setminus\{0\}}{\chi_\Lambda}(w){\chi_\Lambda}'(w) E_1^\ast(w,\Gamma^\vee)=\sum_{w\in \Lambda}' \frac{\chi_\Lambda(w) \chi_\Lambda'(w)} {w}.
\]
But $\Gamma^\vee=\Gamma$. Hence
 \[
 \begin{split}
 \mathfrak{G}_1(0,\chi,\chi')
 =&\sum_{w\in \Lambda}' \frac{\chi_\Lambda(w) \chi_\Lambda'(w)} {w}.  
  \end{split}
 \]

Now, assume that 
$\chi$ and $\chi'$ has same parity. We have 
\[
\sum_{w\in \Lambda}' \frac{
 {}{\chi_\Lambda({w})}\;{}{\chi_\Lambda'( {w})} }{ w} =\sum_{w\in \Gamma}' \frac{
 {}{\chi_\Lambda({-w})}\;{}{\chi_\Lambda'( {-w})} }{- w} =
 -\chi(-1)\chi'(-1)\sum_{w\in \Gamma}' \frac{
 {}{\chi_\Lambda({w})}\;{}{\chi_\Lambda'( {w})} }{ w} .
\]
where we have used \eqref{eq:chipro}. 
Then
\[
\sum_{w\in \Gamma}' \frac{
 {}{\chi_\Lambda({w})}\;{}{\chi_\Lambda'( {w})} }{ w} =0\;.
 \]
\end{proof}
We are now in position to prove the main theorems of the paper:

\begin{theorem}\label{thmH}
Let $\chi$ and $\chi'$ be two Dirichlet characters modulo $f$ and $f'$, respectively, not both principal. Let $H$ be an elliptic function with periods in $\Lambda^\vee$ and poles contained in $\Lambda^\vee$. Then
\[
\sum_{w\in (\Gamma/\Lambda^{\vee})\setminus \{0\}} 
G(w,{\chi_\Gamma})G(w,{\chi'_\Gamma})\, H(w)
= -\sum_{j=2}^{n} h_{-j} \frac{S_{j}(\Gamma;{\chi_\Gamma},{\chi'_\Gamma})}{j!},
\]
where $h_{-j}$ are the coefficients in the Laurent expansion of $H$ at $z=0$,
\[
H(z)=\sum_{j=-n}^{\infty} h_j z^j, \quad h_{-n}\neq 0.
\]
\end{theorem}

\begin{proof}
Consider the function
\[
F(z) := \mathfrak{G}_1(z,\chi,\chi')\, H(z).
\]
By Theorem~\ref{l1}, $\mathfrak{G}_1(z,\chi,\chi')$ is elliptic with respect to $\Lambda^\vee$, hence so is $F(z)$. Therefore, by the residue theorem for elliptic functions,
\[
\sum_{w\in {\Gamma/\Lambda^\vee}} \operatorname{Res} \left(F(z), z=w\right)  = 0.
\]

We compute the residues. At $z=0$, from  the expansion \eqref{eq:G-taylor} and  the Laurent expansion of $H$, we infer the following expression for the residue:
\[
\operatorname{Res}\left(F(z), {z=0} \right)
= \sum_{j=1}^{n} h_{-j} \frac{S_{j}(\Gamma;{\chi_\Gamma},{\chi'_\Gamma})}{j!}.
\]

For $w \in ({\Gamma/\Lambda^\vee})\setminus\{0\}$, Theorem~\ref{l1} gives
\[
\operatorname{Res} \left(F(z), z=w\right) 
= \operatorname{Res}\left( \mathfrak{G}_1(z,\chi,\chi'), {z=w}\right) \cdot H(w)
= G(w,{\chi_\Gamma})G(w,{\chi'_\Gamma})\, H(w).
\]

Summing over all residues and using the residue theorem yields
\[
\sum_{w\in ({\Gamma/\Lambda^\vee})\setminus \{0\}} 
G(w,{\chi_\Gamma})G(w,{\chi'_\Gamma})\, H(w)
+ \operatorname{Res}_{z=0} F(z) = 0,
\]
which gives the desired identity.
\end{proof}

\medskip

The same residue-theorem proof gives:

\begin{theorem}\label{thm:poleS}
Let $H$ be $\Lambda^{\vee}$-periodic with pole classes $S\ni0$ and $S\cap\Gamma=\{0\}$. \[
\sum_{w\in(\Gamma/\Lambda^{\vee})\setminus\{0\}}
G(w,\chi_{\Gamma})G(w,\chi'_{\Gamma})H(w)
=-\sum_{j\ge1}h_{0,-j}\frac{S_{j}(\Gamma;\chi_{\Gamma},\chi'_{\Gamma})}{j!}
-\sum_{s\in S\setminus\{0\}}\sum_{j\ge1}h_{s,-j}\frac{\frak{G}_{1}^{(j-1)}(s,\chi,\chi')}{(j-1)!},
\]
where $h_{s,-j}$ are the coefficients in the Laurent expansion of $H$ at $z=s$,
\[
H(z)=\sum_{j=-n}^{\infty} h_{s,j} (z-s)^j, \quad h_{-n}\neq 0.
\]

\end{theorem}

Theorem~\ref{thmH} and ~\ref{thm:poleS} are viewed as a twisted residue formula on the elliptic curve $\C/\Lambda^\vee$: the function $\mathfrak{G}_1(z,\chi,\chi')$ serves as a kernel whose residues are given by products of Gauss sums, and the identity expresses a weighted trace over ${\Gamma/\Lambda^\vee}$ in terms of the local expansion of $H$ at the origin and $S$.

\begin{corollary}\label{cor:sumSchi}
\begin{enumerate}
\item 
Assume that $\chi$ is primitive with $f\geq 2$ and $f'=1$. Then
\[
\begin{split}
\sum_{w\in {\Gamma/\Lambda^\vee}} {\chi_\Gamma}(w)\,H(w)
=& -\frac{G_\chi}{f}
\sum_{j=1}^{n} h_{-j} \frac{S_{j}(\Gamma;\overline{\chi},1)}{j!}\\
&-\chi(-1)\frac{G_\chi}{f}\sum_{s\in S\setminus\{0\}}\sum_{j\ge1}h_{s,-j}\frac{\frak{G}_{1}^{(j-1)}(s,\overline\chi,1)}{(j-1)!}.
\end{split}
\]
\item 
Assume that $\chi'$ is primitive with $f'\geq 2$ and $f=1$. Then
\[
\begin{split}
\sum_{w\in {\Gamma/\Lambda^\vee}} {\chi_\Gamma'}(w)\,H(w)
=& -\frac{G_{\chi'}}{f'}
\sum_{j=1}^{n} h_{-j} \frac{S_{j}(\Gamma;1,\overline{\chi'})}{j!}\\
&-\chi'(-1)\frac{G_{\chi'}}{f}\sum_{s\in S\setminus\{0\}}\sum_{j\ge1}h_{s,-j}\frac{\frak{G}_{1}^{(j-1)}(s,1,\overline\chi')}{(j-1)!}.
\end{split}
\]

\item 
Assume that $\chi$ and $\chi'$ are both primitive. Then
\[
\begin{split}
\sum_{w\in ({\Gamma/\Lambda^\vee})\setminus \{0\}} 
{\chi_\Gamma}(w){\chi_\Gamma}'(w)\, H(w)
=& -\chi'(-1)\frac{G_\chi G_{\chi'}}{ff'}
\sum_{j=1}^{n} h_{-j} \frac{S_{j}(\Gamma;\overline{\chi},\overline{\chi'})}{j!}\\
&-\chi(-1)\chi'(-1)\frac{G_\chi G_{\chi'}}{ff'}\sum_{s\in S\setminus\{0\}}\sum_{j\ge1}h_{s,-j}\frac{\frak{G}_{1}^{(j-1)}(s,\overline\chi,\overline\chi')}{(j-1)!}.
\end{split}
\]
\end{enumerate}

\end{corollary}

\begin{proof}
\begin{enumerate}
\item 
Assume that $\chi$ is primitive and $f'=1$. Then, using the relation between Gauss sums and characters (see \cite[Theorem 8.15]{Apostol}), we have
\[
G(w,{\chi_\Gamma}) =\chi(-1)\overline{{\chi_\Gamma}}(w)\, G_\chi.
\]
Hence
\[
\sum_{w\in ({\Gamma/\Lambda^\vee})\setminus \{0\}} 
G(w,{\chi_\Gamma})\, H(w)
= G_\chi \sum_{w\in {\Gamma/\Lambda^\vee}} \overline{{\chi_\Gamma(w)}}\, H(w).
\]
Applying Theorem \ref{thmH}, we obtain
\[
\begin{split}
 \sum_{w\in {\Gamma/\Lambda^\vee}} {{\chi_\Gamma(w)}}\, H(w)
=& - \frac{G_{{\chi}}}{f}\sum_{j=1}^{n} h_{-j} \frac{S_j(\Gamma;\overline\chi,1)}{j!}\\
&-\frac{G_\chi}{f}\sum_{s\in S\setminus\{0\}}\sum_{j\ge1}h_{s,-j}\frac{\frak{G}_{1}^{(j-1)}(s,\overline\chi,1)}{(j-1)!}.
\end{split}
\]
where we have used  $G(1,\chi) \overline{G(1,{ \chi})}=f$ and $\overline{G(1,{ \chi})}=G(-1,\overline \chi)=\chi(-1) G_{\overline \chi} $.

\smallskip

\item This can be proved similarly.

\medskip

\item 
Assume that $\chi$ and $\chi'$ are primitive. Using again the Gauss sum identity, $
G(w,{\chi_\Gamma})=G_\chi\, \overline{{\chi_\Gamma}(w)}, 
$ and $
G(w,{\chi'_\Gamma})=G_{\chi'}\, \overline{{\chi'_\Gamma}(w)},$
so
\[
G(w,{\chi_\Gamma})G(w,{\chi'_\Gamma})
= G_\chi G_{\chi'}\, \overline{{\chi_\Gamma}(w)}\,\overline{{\chi'_\Gamma}(w)}.
\]
Thus
\[
\sum_{w} G(w,{\chi_\Gamma})G(w,{\chi'_\Gamma})\, H(w)
= G_\chi G_{\chi'} 
\sum_{w} \overline{{\chi_\Gamma}(w)}\,\overline{{\chi_\Gamma}'(w)}\, H(w).
\]
Applying Theorem \ref{thmH}, we obtain
\[
\begin{split}
\sum_{w\in ({\Gamma/\Lambda^\vee})\setminus \{0\}} 
{\chi_\Gamma}(w){\chi_\Gamma}'(w)\, H(w)
=& -\chi'(-1)\frac{G_\chi G_{\chi'}}{ff'}
\sum_{j=1}^{n} h_{-j} \frac{S_{j}(\Gamma;\overline{\chi},\overline{\chi'})}{j!}\\
&-\chi'(-1)\frac{G_\chi G_{\chi'}}{ff'}\sum_{s\in S\setminus\{0\}}\sum_{j\ge1}h_{s,-j}\frac{\frak{G}_{1}^{(j-1)}(s,\overline\chi,\overline\chi')}{(j-1)!}.
\end{split}
\]

\end{enumerate}
\end{proof}

\section{An elliptic  Verlinde formula}\label{sec:verlinde}
For basic definitions and properties of Jacobi elliptic functions, we refer, for instance, to~\cite{NIST2010}. Let 
$k\in (0,1)$ denotes  a real modulus, let   $u=k^2$, $K=K(k)$ denotes Legendre complete integrals of the first kind, $K'=K(\sqrt{1-k^2})$, and
\[
L=2K\mathbb{Z}+2iK'\mathbb{Z}.
\]
We consider the Jacobi elliptic function $\operatorname{sn}$ with modulus $k$. Then $\operatorname{sn}^2$ has period lattice $L$, and the zeros of $\operatorname{sn}$ are precisely the points of $L$; see~\cite[\S22.4]{NIST2010}.

\medskip

In this section, we establish elliptic Verlinde-type formulas.

\begin{theorem}\label{thm:mainV}
Let $g\ge1$.
 For every lattice $\Lambda\supset L$ of finite index $n$, the sum
\[
\begin{split}
\sum_{w\in(\Lambda/L)\setminus\{0\}}\sn^{-2g}(w)
 \in  \Q[u,G_2(L),G_2(\Lambda), G_4(\Lambda),G_6(\Lambda)]
\end{split}
\]
belongs to 
the $\Q$ algebra generated by 
$u$, $G_2(L), G_2(\Lambda), G_4(\Lambda)$ and $G_6(\Lambda)$, where  $G_{2k}(L)$  are the  Eisenstein sums associated with a lattice $L$.
\end{theorem}

By Newton's identities, this theorem immediately implies that the values of $\sn$ on $\Lambda/L$ are algebraic over  $ \Q[u,G_2(L),G_2(\Lambda), G_4(\Lambda),G_6(\Lambda)]$.
Also, it  has an interesting form in the following cases $\Lambda=N^{-1}L$ and $\Lambda=L+\Z\,\tfrac{2K}{N}$, where $N$ is a positive integer:

\begin{corollary}\label{cor:full}
Let $\Lambda=N^{-1}L$,  with $N$ is an integer $\ge2$. Then \[
\sum_{w\in(N^{-1}L/L)\setminus\{0\}}\sn^{-2g}(w)=\sum_{\ell=2}^{g}c^{(g)}_{g-\ell}\,G_{2\ell}(L)\,N^{2k}
+\kappa_g\,N^2
-c_g 
 \in\ \Q[u].
\]
where 
$
\kappa_g=c_g^{(g)}-\sum_{\ell=2}^{g}c_{g-\ell}^{(g)}G_{2\ell}(L).
$ In particular $\sum_{w\in(N^{-1}L/L)\setminus\{0\}}\sn^{-2}(w)=(N^2-1)(1+u)/3$.
\end{corollary}
  
  \medskip

  
\begin{corollary}\label{cor:verlinde}
Let $L_N:=L+\Z\,\tfrac{2K}{N}$, so that $n=N$ and $L_N/L$ is cyclic, generated by the image of $2K/N$. Then
\[
\lim_{u\to0^+}\sum_{w\in(L_N/L)\setminus\{0\}}\sn^{-2g}(w)=V_g(N):=\sum_{m=1}^{N-1}\frac{1}{\sin^{2g}(\pi m/N)},
\]
and
\[
V_g(N)={2\sum_{\ell=0}^{g-1}c_\ell\,  \frac{\zeta(2(g-\ell))}{\pi^{2(g-\ell)}}
\bigl(N^{2(g-\ell)}-N\bigr)+(N-1)\,c_g},
\]
where 
 $c_\ell$ is the coefficient of $z^{2\ell}$ in $(z/\sin z)^{2g}$.
\end{corollary}

\begin{example} We explicit further 
Corollary~\ref{cor:verlinde}  for $g=1,2,3$:
\begin{itemize}
\item $g=1$: $c^{{}}_0=1$, $c^{{}}_1=\tfrac13$, and
\[
V_1(N)=\tfrac13(N^2-N)+\tfrac13(N-1)=\tfrac{N^2-1}{3}.
\]
\item $g=2$: $(z/\sin z)^4=1+\tfrac23z^2+\tfrac{11}{45}z^4+\cdots$, and
\[
V_2(N)=\tfrac{1}{45}(N^4-N)+\tfrac23\cdot\tfrac13(N^2-N)+\tfrac{11}{45}(N-1)=\tfrac{N^4+10N^2-11}{45}=\tfrac{(N^2-1)(N^2+11)}{45}.
\]
\item $g=3$: $(z/\sin z)^6=1+z^2+\tfrac{8}{15}z^4+\tfrac{191}{945}z^6+\cdots$, and
\[
V_3(N)=\tfrac{2}{945}(N^6-N)+\tfrac{1}{45}(N^4-N)+\tfrac{8}{15}\cdot\tfrac13(N^2-N)+\tfrac{191}{945}(N-1).
\]
\[
=\frac{2}{945}(N^2-1)(2N^4+23N^2+191).
\]
\end{itemize}
\end{example}

\begin{remark}\label{rmk:coefN} 
In 
 Corollary~\ref{cor:verlinde}, the coefficient of $N$ is $c_g-\sum_{\ell=0}^{g-1}c_\ell b_{g-\ell}$. It vanishes because
\[
\sum_{\ell=0}^{g-1}c_\ell\,b_{g-\ell}=c_g,
\]
where $b_k=\frac{2\zeta(2k)}{\pi^{2k}}
=\frac{(-1)^{k+1}2^{2k}B_{2k}}{(2k)!}$. Since $z\cot z=1-\sum_{k\ge1}b_k z^{2k}$, the left side is the coefficient of $z^{2g}$ in
\[
\Bigl(\frac{z}{\sin z}\Bigr)^{2g}(1-z\cot z).
\]
That equals
\begin{align*}
c_g
-[z^{2g}]\,\frac{z^{2g+1}\cos z}{\sin^{2g+1}z}
&=c_g
-\operatorname{Res}_{z=0}\frac{\cos z}{\sin^{2g+1}z}
=c_g,
\end{align*}
because
\[
\frac{\cos z}{\sin^{2g+1}z}
=-\frac1{2g}\bigl(\sin^{-2g}z\bigr)'
\]
is an exact derivative of a Laurent series, so its residue is $0$. So, our formula  coincides with \cite{Zagier1996}.

\end{remark}
  
\bigskip

Let  $\Lambda\subset\C$  be a lattice.
We use the following standard facts (see  \cite[p. 120]{rademacher1973}, \cite{Weil}, Ch.~VIII, and \cite[pp. 242-243]{CW}): Let 
$\wp_\Lambda$ denotes Weierstrass function associated with $\Lambda$. We have 
\begin{equation}\label{eq:laurent}
\wp_\Lambda(z)=z^{-2}+\sum_{k\ge1}(2k+1)G_{2k+2}(\Lambda)\,z^{2k},
\end{equation}
\begin{equation}\label{eq:deriv}
\wp_\Lambda^{(j)}(z)=(-1)^j(j+1)!\sum_{\lambda\in\Lambda}\frac{1}{(z+\lambda)^{j+2}}\qquad(j\ge1),
\end{equation}

\begin{equation}\label{eq:E2}
\wp_\Lambda(z)+{G_2}(\Lambda)=\lim_{s\to0^+}\sum_{\lambda\in\Lambda}\frac{1}{(z+\lambda)^{2}|z+\lambda|^{2s}}\qquad(z\notin\Lambda).
\end{equation}
where \[
G_{2k}(\Lambda)=\sum_{\lambda\in\Lambda\setminus\{0\}}\lambda^{-2k}\quad(k\ge 2),\qquad
{G_2}(\Lambda)=\lim_{s\to0^+}\sum_{\lambda\in\Lambda\setminus\{0\}}\lambda^{-2}|\lambda|^{-2s},
\]
see  \cite[\S 63]{rademacher1973}.

\bigskip

Fix a lattice $\Lambda\supset L$ of index $n=[\Lambda:L]$. Since $\sn^{-2g}$ is $L$-periodic and has poles only on $L$, the sum
\[
\sum_{w\in(\Lambda/L)\setminus\{0\}}\sn^{-2g}(w)
\]
is a well-defined finite sum.  For $g\geq1$, define the coefficients $c_\ell^{(g)}\in\mathbb{C}$ by
\[
\left(\frac{z}{\operatorname{sn} z}\right)^{2g}
=\sum_{\ell\geq0}c_\ell^{(g)}\,z^{2\ell}.
\]
These coefficients can be computed recursively; see, for instance, \cite{wrigge1981}.

Then, we prove the following technical lemmas needed for the statement and the proof of the main results of this section.
\begin{lemma}\label{lem:basic}
\begin{enumerate}
\item[(i)] $c^{(g)}_\ell\in\Q[u]$ for all $g,\ell$, and $c^{(g)}_0=1$.
\item[(ii)]  $G_{2k}(L)=c^{(1)}_k/(2k-1)\in\Q[u]$ for all $k\ge2$.
\end{enumerate}
\end{lemma}

\begin{proof}

 The function $\sn^{-2}-\wp_L$ is $L$-periodic, and its only possible poles lie on $L$, since the zeros of $\sn$ are the points of $L$. From $\sn z=z-\tfrac{1+u}{6}z^{3}+\mathcal{O}(z^{5})$ (see for instance \cite[p. 558]{NIST2010}) we get
\[
\sn^{-2}z=z^{-2}\Bigl(1-\tfrac{1+u}{6}z^{2}+\mathcal{O}(z^{4})\Bigr)^{-2}=z^{-2}+\tfrac{1+u}{3}+\mathcal{O}(z^2),
\]
while $\wp_L(z)=z^{-2}+\mathcal{O}(z^2)$ by \eqref{eq:laurent}. Hence the difference is holomorphic at $0$, so it is an entire elliptic function, hence constant, equal to $(1+u)/3$. This gives 
\begin{equation}\label{eq:snP}
\sn^{-2}=\wp_L+\dfrac{1+u}{3}.
\end{equation}

\medskip

 Write $\sn z=\sum_{m\ge0}a_{2m+1}z^{2m+1}$ with $a_1=1$. $\sn$ satisfies a differential equation $\sn''=-(1+u)\sn+2u\,\sn^{3}$, see \cite[\S 22.13]{NIST2010}. This gives a recursion expressing $a_{2m+3}$ through $a_1,\dots,a_{2m+1}$ with coefficients in $\Q[u]$. Hence $\sn z/z=1+\sum_{m\ge1}a_{2m+1}z^{2m}$ is a power series over $\Q[u]$ with constant term $1$, and so are all its negative powers. In particular $c_0^{(1)}=1$. This ends the proof of $(i)$.

\medskip

Let us prove the last assertion. 
 By \eqref{eq:laurent} and \eqref{eq:snP}, the coefficient of $z^{2k}$ in $\sn^{-2}$ is $(2k+1)G_{2k+2}(L)$ for $k\ge1$, and by definition it is $c^{(1)}_{k+1}$. Thus $G_{2j}(L)=c^{(1)}_j/(2j-1)$ for $j\ge2$.
\end{proof}

\begin{lemma}\label{lem:dist}
Let $\Lambda\supset L$ be two lattices of $\C$ of finite index $n$. For all $z\in \C\setminus \Lambda$, we have the following:
\begin{enumerate}
\item[(i)] For $m\ge1$, $\displaystyle\sum_{w\in \Lambda/L}\wp_L^{(m)}(z+w)=\wp_\Lambda^{(m)}(z)$, where $\wp^{(m)}$ means the $m$-th derivative.
\item[(ii)] 
\[\displaystyle\sum_{w\in \Lambda/L}\wp_L(z+w)=\wp_\Lambda(z)+{G_2}(\Lambda)-n{G_2}(L)\] 
\end{enumerate}
\end{lemma}

\begin{proof}
 By \eqref{eq:deriv}, for $m\ge1$ the series for $\wp_L^{(m)}$ converges absolutely, and the sum over a system of representatives $w$ of $\Lambda/L$ of the sums over $\lambda\in L$ is the sum over $L$, which is $\wp_L^{(m)}(z)$ by \eqref{eq:deriv} for $L$. This proves (i).
 
 \smallskip

 By (i) with $m=1$, the  meromorphic function $\sum_{w\in \Lambda/L}\wp_L(z+w)-\wp_\Lambda(z)$ has zero derivative, so it is a constant. Both $\wp_L$ and $\wp_\Lambda$ have zero constant term at $z=0$ by \eqref{eq:laurent}, and $\wp_L(z+w)$ is holomorphic at $z=0$ for $w\notin L$. Hence
\[
\sum_{w\in \Lambda/L}\wp_L(z+w)-\wp_\Lambda(z)=\sum_{w\in(\Lambda/L)\setminus\{0\}}\wp_L(w).
\]
Take $\Re (s)>0$ and consider $F(w,s)=\sum_{\lambda\in L}(w+\lambda)^{-2}|w+\lambda|^{-2s}$, which depends only on $w+L$. Summing over the nonzero classes of $\Lambda/L$ gives, by absolute convergence,
\[
\sum_{w\in(\Lambda/L)\setminus\{0\}}F(w,s)=\sum_{\omega\in \Lambda\setminus L}\omega^{-2}|\omega|^{-2s}
=\sum_{\omega\in \Lambda\setminus\{0\}}\omega^{-2}|\omega|^{-2s}-\sum_{\lambda\in L\setminus\{0\}}\lambda^{-2}|\lambda|^{-2s}.
\]
Letting $s\to0^+$ and using \eqref{eq:E2} for $L$ on the left,
\[
\sum_{w\in(\Lambda/L)\setminus\{0\}}\bigl(\wp_L(w)+{G_2}(L)\bigr)={G_2}(\Lambda)-{G_2}(L).
\]
Since $\#\bigl((\Lambda/L)\setminus\{0\}\bigr)=n-1$, this concludes the proof of $(ii).$

\end{proof}

Now we prove Theorem \ref{thm:mainV}:

\begin{proof}[Proof of Theorem~\ref{thm:mainV}]
Put $f=\sn^{-2g}$, an elliptic function for $L$ whose only poles lie on $L$.  With $\wp=\wp_L$,

For $m\ge1$, \eqref{eq:laurent} gives the Laurent expansion of the $m$-th derivative of 
$\wp_L$:
\[
\wp_L^{(2m)}(z)=(2m+1)!\,z^{-2m-2}+(2m+1)!\,G_{2m+2}(L)+\mathcal{O}(z^2),
\]
the Laurent series containing only even powers; for $m=0$, $\wp(z)=z^{-2}+\mathcal{O}(z^2)$ has zero constant term. Take $m=g-\ell-1$, so that $(2m+1)!=(2g-2\ell-1)!$ and $z^{-2m-2}=z^{2\ell-2g}$. Then the following function
\[
h:=f-\sum_{\ell=0}^{g-1}\frac{{c_\ell^{(g)}}}{(2g-2\ell-1)!}\,\wp^{(2(g-\ell-1))}
\]
has no principal part at $0$. It is elliptic and holomorphic, hence constant, which we denote by $\kappa_g$. That is
\begin{equation}\label{eq:sn2g}
\sn^{-2g}(z)=\sum_{\ell=0}^{g-1}\frac{{c_\ell^{(g)}}}{(2g-2\ell-1)!}\,\wp_L^{(2(g-\ell-1))}(z)+\kappa_g.
\end{equation}
From the Laurent series of these functions, it is easy to see that
\[
\kappa_g=c_g^{(g)}-\sum_{\ell=0}^{g-2}{c_\ell^{(g)}}\,G_{2(g-\ell)}(L).
\]
Sum \eqref{eq:sn2g}   over $z+w$, $w\in \Lambda/L$, using $L$-periodicity of $f$, and apply Lemma~\ref{lem:dist}(i) for $\ell\le g-2$ (here $m=g-\ell-1\ge1$, so the order $2m$ is at least $2$) and Lemma~\ref{lem:dist}(ii) for $\ell=g-1$:
\[
\sum_{w\in \Lambda/L}f(z+w)=\sum_{\ell=0}^{g-2}\frac{{c_\ell^{(g)}}}{(2g-2\ell-1)!}\,\wp_L^{(2(g-\ell-1))}(z)
+c_{g-1}^{(g)}\left\{\wp_L(z)+G_2(\Lambda)-nG_2(L)\right\}+n\,\kappa_g .
\]
Compare the constant terms at $z=0$. On the left, the term $w=0$ contributes $c_g^{(g)}$ and each $f(z+w)$ with $w\notin L$ is holomorphic at $0$, so the constant term is $c_g^{(g)}+\sum_{w\in(\Lambda/L)\setminus\{0\}}\sn^{-2g}(w)$. On the right, the constant term of $\wp_L^{(2m)}$ is $(2m+1)!\,G_{2m+2}(L)$ for $m\ge1$, and $\wp_L$ has none. Hence
\[
\begin{split}
c_g^{(g)}+\sum_{w\in(\Lambda/L)\setminus\{0\}}\sn^{-2g}(w)=&\sum_{\ell=0}^{g-2}{c_\ell^{(g)}}\,G_{2(g-\ell)}(\Lambda)+c_{g-1}\,(G_2(\Lambda)-nG_2(L))+n\,c_g\\
&-n\sum_{\ell=0}^{g-2}{c_\ell^{(g)}}\,G_{2(g-\ell)}(L),
\end{split}
\]

This gives
\begin{equation}\label{eq:ccc}
\begin{split}
\sum_{w\in(\Lambda/L)\setminus\{0\}}\sn^{-2g}(w)=&\sum_{\ell=0}^{g-1}{c_\ell^{(g)}}\left(G_{2(g-\ell)}(\Lambda)-n\,G_{2(g-\ell)}(L)\right)
+(n-1)\,c_g^{(g)}.
\end{split}
\end{equation} 
Using Lemma~\ref{lem:basic}(i),(ii) this sum is clearly in $\Q[u, G_2(\Lambda)-nG_2(L),G_4(\Lambda),G_6(\Lambda)]$.
\end{proof}

It remains to prove Corollary ~\ref{cor:full}.
\begin{proof}[Proof of Corollary~\ref{cor:full}]

Here $[N^{-1}L:L]=n=N^2$ and $G_{2k}(N^{-1}L)=N^{2k}G_{2k}(L)$ for $k\ge2$. Also, we verify that ${G_2}(N^{-1}L)=N^{2}{G_2}(L)$, so $G_2(\Lambda)-nG_2(L)=N^2{G_2}(L)-N^2{G_2}(L)=0$. Substituting in \eqref{eq:ccc} gives the formula:
 \begin{equation}\label{eq:612_1}
\sum_{w\in(N^{-1}L/L)\setminus\{0\}}\sn^{-2g}(w)
=\sum_{\ell=0}^{g-2}{c_\ell^{(g)}}\bigl(N^{2(g-\ell)}-N^{2}\bigr)G_{2(g-\ell)}(L)+(N^{2}-1)\,c_g\ \in\ \Q[u].
\end{equation} The fact that this sum belongs to $\Q[u]$, follows from the fact that the  coefficients of the formula are  in $\Q[u]$ which is proved in Lemma~\ref{lem:basic}. For $g=1$ the sum over $\ell$ is empty and $c_1=(1+u)/3$.

\end{proof}

\begin{proof}[Proof of Corollary~\ref{cor:verlinde}]
For $0<m<N$ the points $2Km/N$ represent the nonzero classes of $L_N/L$, and $\sn(2Km/N,k)\to\sin(\pi m/N)\neq0$ as $u\to0^+$, since $K\to\pi/2$ (see \cite[\S 22.5(ii)]{NIST2010}). So $\sum_{w\in(L_N/L)\setminus\{0\}}\sn^{-2g}(w)\to V_g(N)$, and it remains to take the limit of the right-hand side of Theorem~\ref{thm:mainV}  with $n=N$.

\smallskip

For $\Lambda=\Z\omega_1+\Z\omega_2$, $\Im (\omega_1/\omega_2)>0$, $\tau=\omega_1/\omega_2$, one has $G_{2k}(\Lambda)=\omega_2^{-2k}G_{2k}(\tau)$ and ${G_2}(\Lambda)=\omega_2^{-2}\bigl(G_2(\tau)-\pi/\Im \tau\bigr)$, with $G_{2k}(\tau)\to2\zeta(2k)$ as $\Im \tau\to\infty$, where this limit follows from the $q=e^{2\pi i \tau}$-expansion of $G_{2k}(\Gamma)$ given in \cite[p. 122]{rademacher1973} (note that in this reference $\tau=\omega_2/\omega_1$) and the well known Euler's formula:   \[
\zeta(2k) = \frac{(-1)^{k+1} 2^{2k-1}}{(2k)!} \pi^{2k} B_{2k}\quad \text{for all }k\geq 1.
\]

\medskip

For $L$ take $\omega_2=2K\to\pi$, $\omega_1=2iK'$; for $L_N$ take $\omega_2=2K/N$, $\omega_1=2iK'$. In both cases $\Im \tau\to\infty$ as $u\to0^+$, because $K'\to\infty$ (for these limiting values see \cite[\S 22.5(ii)]{NIST2010}). Therefore
\[
G_{2k}(L)\to \frac{2\zeta(2k)}{\pi^{2k}},\quad G_{2k}(L_N)\to N^{2k}\frac{2\zeta(2k)}{\pi^{2k}} \ (k\ge2),\quad {G_2}(L)\to \frac{2\zeta(2)}{\pi^{2}},\quad {G_2}(L_N)\to N^2\frac{2\zeta(2)}{\pi^{2}} .
\]
Moreover ${c_\ell^{(g)}}(u)\to c_\ell$, since ${c_\ell^{(g)}}\in\Q[u]$ and $\sn\to\sin$ at $u=0$. Substituting these limits into \eqref{eq:612_1}, with the term $\ell=g-1$ equal to $2\frac{\zeta(2)}{\pi^2}c^{}_{g-1}\bigl(N^2-N\bigr)$, gives the stated formula.
\end{proof}

\section{The twisted sums associated with  $\sn^{-2g}(w)$}
\label{sec:chisn}
We retain the notation introduced in Paragraph \ref{par:periodicchi}.
Let $\chi_\Gamma$ be the periodic function induced by two Dirichlet
characters $\chi$ and $\chi'$ that are not both principal.

In this section, the Jacobi elliptic function $\operatorname{sn}$ is
associated with the lattice $\Lambda^\vee=\Z \omega_1+\Z \omega_2$, rather than with $L$,
as in the preceding section. 
We may now apply the main summation theorem, more specifically its corollary  \ref{cor:sumSchi}, to obtain
\[
\sum_{w\in\Gamma/\Lambda^\vee}
\frac{\chi_\Gamma(w)}{\sn^{2g}(w)}
=
-\frac{G_\chi}{f}
\sum_{\ell=1}^{g}
c^{(g)}_{g-\ell}\frac{S_{2\ell}(\Gamma;\chi,1)}{2\ell!}.
\]
Recall that
\[
S_j(\Gamma;\chi_\Gamma,1)
=
\sum_{\rho\in\Gamma/\Lambda^\vee}
\chi_\Gamma(\rho)
S_j\bigl(\Gamma;(\kappa\circ v)(\rho)\bigr).
\]

\medskip

In what follows, we develop an alternative approach  that, first  assumes  only that $\chi_L$ is periodic, $\chi_L(0)=0$ and $\sum_{w}\chi_L(w)=0$, and furthermore is 
better suited to studying the degeneration as
$\Im(\tau)\to+\infty$.

In the twisted context, it is natural to define
\[
G_2(L, \chi_L):=\lim_{s\to 0^+} \sum_{w\in L} \frac{\chi_L(w)}{w^2|w|^{2s}}, \quad G_k(L, \chi_L):=\lim_{s\to 0^+} \sum_{w\in L} \frac{\chi_L(w)}{w^{2k}}\quad \text{for all }k\geq 2
\]

We show below that $G_{2k}(L,\chi_L)$ converge. 
By \eqref{eq:E2}, we see that 
\[
\sum_{w\in L/\Lambda^\vee}\chi_L(w) \wp_{\Lambda^\vee}(z+w)
+\sum_{w\in L/\Lambda^\vee}\chi_L(w) G_2(\Lambda^\vee)=
\lim_{s\to 0^+} \sum_{w\in L} \frac{\chi_L(w)}{(z+w)^2|z+w|^{2s}}
\]
On other hand, note that $\sum_{w\in L} \frac{\chi_L(w)}{(z+w)^2|z+w|^{2s}}
=\sum_{w\in L\setminus \{0\}} \left(\frac{\chi_L(w)}{(z+w)^2}-\frac{\chi_L(w)}{w^2}\right) \frac{1}{|z+w|^{2s}}+\sum_{w\in L\setminus \{0\}}\frac{\chi_L(w)}{w^2 |z+w|^{2s}}
$. The first sum converges as $s\to 0^+$, thanks to the abolute convergence of $\wp$, to $\sum_{w\in L\setminus \{0\}} \left(\frac{\chi_L(w)}{(z+w)^2}-\frac{\chi_L(w)}{w^2}\right) $. So
\[
\lim_{s\to 0^+} \sum_{w\in L} \frac{\chi_L(w)}{(z+w)^2|z+w|^{2s}}
=\sum_{w\in L\setminus \{0\}} \left(\frac{\chi_L(w)}{(z+w)^2}-\frac{\chi_L(w)}{w^2}\right) +\lim_{s\to 0^+}\sum_{w\in L\setminus \{0\}}\frac{\chi_L(w)}{w^2 |z+w|^{2s}}
\]

Gathering this, we get 
\begin{equation}\label{eq:G2chi}
\begin{split}
\sum_{w\in L/\Lambda^\vee}\chi_L(w) \wp_{\Lambda^\vee}(w)
+&\sum_{w\in L/\Lambda^\vee}\chi_L(w) G_2(\Lambda^\vee)\\
&=
\lim_{s\to 0^+}\sum_{w\in L\setminus \{0\}}\frac{\chi_L(w)}{w^2 |w|^{2s}}=G_2(L,\chi_L)
\end{split}
\end{equation}
and (combining normal convergence with legitimate the interchange of limit to $s=0$ and derivatives), we get also
\begin{equation}\label{eq:Glchi}
\begin{split}
\sum_{w\in L/\Lambda^\vee}\chi_L(w) \wp^{(2\ell)}_{\Lambda^\vee}(w)
=(2\ell+1)!G_{2\ell+2}(L,\chi_L).
\end{split}
\end{equation}

\begin{theorem}\label{thm:sn1} With the above notations, we have 
\begin{equation}\label{eq:chisnP2}
\begin{split}
\sum_{w\in(L/\Lambda^\vee)\setminus\{0\}}
\frac{\chi_\Gamma(w)}{\operatorname{sn}^{2g}(w)}
&=
\sum_{\ell=0}^{g-1}
c_{g-\ell-1}^{(g)}
G_{2\ell+2}(L,\chi_L).
\end{split}
\end{equation}
\end{theorem}

\begin{proof}
Recall the identity \eqref{eq:sn2g},
\[
\operatorname{sn}^{-2g}(z)
=
\sum_{\ell=0}^{g-1}
\frac{c_\ell^{(g)}}{(2g-2\ell-1)!}
\wp_{\Lambda^\vee}^{(2(g-\ell-1))}(z)
+\kappa_g,
\]
which was established earlier. Comparing the Laurent expansions
of the functions appearing in this identity, we readily obtain
\[
\kappa_g
=
c_g^{(g)}
-
\sum_{\ell=0}^{g-2}
c_\ell^{(g)}G_{2(g-\ell)}(\Lambda^\vee).
\]

Multiplying both sides by $\chi_L(w)$ and summing over the
nonzero classes of $L/\Lambda^\vee$, we obtain
\begin{equation}\label{eq:chisnP}
\begin{split}
\sum_{w\in(L/\Lambda^\vee)\setminus\{0\}}
\frac{\chi_\Gamma(w)}{\operatorname{sn}^{2g}(w)}
&=
\sum_{\ell=0}^{g-1}
\frac{c_\ell^{(g)}}{(2g-2\ell-1)!}
\sum_{w\in(L/\Lambda^\vee)\setminus\{0\}}
\chi_L(w)
\wp_{\Lambda^\vee}^{(2(g-\ell-1))}(w)
\\
&=
\sum_{\ell=0}^{g-1}
\frac{c_{g-\ell-1}^{(g)}}{(2\ell+1)!}
\sum_{w\in(L/\Lambda^\vee)\setminus\{0\}}
\chi_L(w)\wp_{\Lambda^\vee}^{(2\ell)}(w).
\end{split}
\end{equation}
Now, we conclude the proof using \eqref{eq:G2chi} and \eqref{eq:Glchi}.

\end{proof}
 We establish the following proposition.

\begin{proposition}\label{eq:propchisn} Let $L:=\Lambda^\vee+\Z\,\tfrac{2K}{N}$, so that $n=N$ and $L/\Lambda^\vee$ is cyclic, generated by the image of $2K/N$.
We have

 \[
\lim_{\Im(\tau)\to+\infty}G_{2\ell+2}(L,\chi_L)=2\Bigl(\frac N\pi\Bigr)^{2\ell+2}L(\chi,2\ell+2)
\]
\end{proposition}

To the best of our knowledge, this limit has not been
explicitly established in the literature. We provide a proof below.

\begin{proof}
We first determine the limit
\[
\lim_{\Im(\tau)\to+\infty}\wp(w).
\]

Let $R>0$ and suppose that $|u|<R$.
Adapting the argument in \cite[p.~118]{rademacher1973}, we obtain
\[
\sum_{\substack{
\lambda=m\omega_1+n\omega_2\in\Lambda^\vee\\
m\neq 0,\ |\lambda|>2R}}
\left|
\frac{1}{(u-m\omega_1-n\omega_2)^2}
-
\frac{1}{(m\omega_1-n\omega_2)^2}
\right|
\leq
16R
\sum_{\substack{
\lambda=m\omega_1+n\omega_2\in\Lambda^\vee\\
m\neq 0,\ |\lambda|>2R}}
\frac{1}{|\lambda|^3}.
\]

Writing $x=\Re(\tau)$ and $y=\Im(\tau)$, we have
\[
|\lambda|^3
=
|n\omega_1+m\omega_2|^{3/2}
=
|\omega_2|^{3/2}|n\tau+m|^3
=
|\omega_2|^{3/2}
\left|(nx+m)^2+m^2y^2\right|^{3/2}.
\]

It therefore suffices to study the following sum:
\[
\sum_{\substack{
\lambda=m\omega_1+n\omega_2\in\Lambda^\vee\\
m\neq 0,\ |\lambda|>2R}}
\frac{1}{\left|(nx+m)^2+m^2y^2\right|^{3/2}}.
\]

This sum is bounded above by
$
\int_{\mathbb R}\int_1^\infty
\frac{dt\,ds}{\bigl((sx+t)^2+y^2t^2\bigr)^{3/2}},
$
which, for sufficiently large $y$, is itself bounded above by
$
\int_{\mathbb R}\int_1^\infty
\frac{dt\,ds}{\bigl((sx+t)^2+t^2\bigr)^{3/2}}.
$
One readily verifies that the latter integral is finite.
Hence, by the dominated convergence theorem, we obtain
\[
\lim_{y\to+\infty}
\int_{\mathbb R}\int_1^\infty
\frac{dt\,ds}{\bigl((sx+t)^2+y^2t^2\bigr)^{3/2}}
=0.
\]

It follows that
\[
\sum_{\substack{
\lambda=m\omega_1+n\omega_2\in\Lambda^\vee\\
m\neq 0,\ |\lambda|>2R}}
\frac{1}{|\lambda|^3}
\longrightarrow 0
\qquad\text{as }\Im(\tau)\to+\infty.
\]

Now, writing
\begin{align*}
\wp(u)
&=
\frac{1}{u^2}
+
\frac{1}{\omega_2^2}
\sum_{n\neq 0}
\left(
\frac{1}{(u/\omega_2-n)^2}
-\frac{1}{n^2}
\right)
\\
&\quad+
\frac{1}{\omega_2^2}
\sum_{\substack{n\in\mathbb Z\\m\neq 0}}
\left(
\frac{1}{(u/\omega_2-m\tau-n)^2}
-
\frac{1}{(m\omega_1+n\omega_1)^2}
\right),
\end{align*}
we split the second sum into two parts: a finite sum and
a remaining sum, which has been estimated above.
Both sums tend to zero as $\Im(\tau)\to+\infty$.

Consequently, writing $u=\alpha \omega_1+\beta \omega_2$, which we assume $\neq 0$, with $\alpha,\beta\in \R$. If $\alpha\neq 0$, then $\lim_{\Im(\tau)\to +\infty}\wp(u)=0$. When $\alpha=0$, we get (recaling that $\omega_2=2K\to \pi$)
\begin{align*}
\lim_{\Im(\tau)\to+\infty}\wp(u)
&=
\frac{1}{\pi^2\beta^2}
+\frac{1}{\pi^2}
\sum_{n\neq 0}
\left(
\frac{1}{(\beta -n)^2}
-\frac{1}{n^2}
\right)
\\
&=\frac{1}{\pi^2\beta^2}+
\frac{1}{\pi^2}\sum_{n\in \Z\setminus \{0\}} \frac{1}{(n-\beta)^2}
-
\frac{2}{\pi^2}\zeta_{\mathbb Q}(2).
\end{align*}

A similar argument yields the corresponding degeneration
formula for the even-order derivatives $\wp^{(2\ell)}(u)$.
More precisely, for every $\ell\geq 1$,  and $u=\beta \omega_2$, with $\beta \neq 0$ we obtain
\[
\lim_{\Im(\tau)\to+\infty}\wp^{(2\ell)}(u)
=
\frac{(2\ell+1)!}{(\pi \beta)^{2\ell+2}}
+\frac{(2\ell+1)!}{\pi^{2\ell+2}} \sum_{n\in \Z\setminus \{0\}} \frac{1}{(n-\beta)^{2\ell+2}}.
\]

We therefore obtain
\[
\begin{split}
\lim_{\Im(\tau)\to+\infty}
\sum_{w\in(L/\Lambda^\vee)\setminus\{0\}}&
\chi_L(w)\wp_{\Lambda^\vee}^{(2\ell)}(w)\\
=&\frac{(2\ell+1)!}{\pi^{2\ell+2}}
\sum_{a=1}^{N-1}
\chi(a) \sum_{n\in \Z\setminus \{0\}} \frac{1}{(n-\frac{a}{N})^{2\ell+2}}
\end{split}
\]

Assuming that $\chi(-a)=\chi(a)$ (i.e. $\chi$ is an even periodic function, not necessarily a Dirichlet character).
\[
\begin{split}
\lim_{\Im(\tau)\to+\infty}
\sum_{w\in(L/\Lambda^\vee)\setminus\{0\}}&
\chi_L(w)\wp_{\Lambda^\vee}^{(2\ell)}(w)=2(2\ell+1)!
\left(\frac{N}{\pi}\right)^{{2\ell+2}} L(\chi,2\ell+2).
\end{split}
\]
 
 Recalling \eqref{eq:chisnP}, we conclude the proof of the proposition.

\end{proof}

We examine the behavior of the points
$w(\tau):=w\in (\Lambda^\vee+\Z\frac{2K}{N})/\Lambda^\vee$ as $\Im(\tau)\to+\infty$.
Each such point converges to an element of
\[
0, \frac{\pi}{N},\ldots, \frac{\pi (N-1)}{N}.
\]
So,
using Proposition \ref{eq:propchisn}, we obtain
\begin{equation}\label{eq:degXie}
\sum_{a=1}^{N-1}\frac{\chi(a)}{\sin^{2g}(\pi a/N)}
=2\sum_{\ell=0}^{g-1}c^{(g)}_{g-\ell-1}
\Bigl(\frac N\pi\Bigr)^{2\ell+2}L(\chi,2\ell+2),
\end{equation}
which is the second formula of \cite[Theorem~A]{xie2024}. Here $L(\chi,s)=\sum_{k=1}^\infty \chi(k)k^{-s}$ and 
$\chi$ is an even Dirichlet character modulo $N$. \\

\section{On the twisted sums associated with $\operatorname{cs}(w)/\operatorname{sn}(w)^{2g}$}
\label{sec:cssn}

Let $k\in(0,1)$. The function
\[
H_g(z)=\frac{\operatorname{cs}(z)}{\operatorname{sn}(z)^{2g}}
\]
is elliptic with respect to the lattice
\[
\Omega:=\mathbb Z(2K)+\mathbb Z(4iK'),
\]
and has poles at $0$ and $2iK'$ modulo $\Omega$, where
$K=K(k)$ and $K'=K(\sqrt{1-k^2})$ are the complete elliptic
integrals of the first kind. The principal part of its Laurent
expansion at the origin involves only odd negative powers of $z$.
Moreover, its trigonometric degeneration is precisely
\[
\frac{\cot z}{\sin^{2g}z}.
\]

The standard transformation laws for the Jacobi elliptic functions
$\operatorname{sn}$ and $\operatorname{cn}$ give
\begin{equation}\label{eq:Hg}
H_g(z+2K)=H_g(z),
\qquad
H_g(z+2iK')=-H_g(z).
\end{equation}

Set $\omega_1=4iK'$ and $\omega_2=2K$. For simplicity, we take
\[
L:=\mathbb Z\left(\frac{\omega_1}{f}\right)+\mathbb Z\omega_2,
\]
where $f\geq 3$ is odd. Thus, $\omega_1/2\notin L$, and
$L\supset\Omega$. We may therefore apply Theorem~\ref{thm:poleS}
to this pair of lattices. We obtain
\begin{equation}\label{eq:cccc1}
\begin{split}
\sum_{w\in (L/\Omega)\setminus\{0\}}
\chi_L(w) H_g(w)
={}&-\frac{G_\chi}{f}
\sum_{j=0}^{g}c_{g,j}
\frac{S_{2j+1}(L;\overline{\chi},1)}{(2j+1)!}\\
&+\frac{G_\chi}{f}
\sum_{j=0}^{g}c_{g,j}
\frac{\mathfrak G_1^{(2j)}
\left(\frac{\omega_1}{2},\overline{\chi},1\right)}
{(2j)!}.
\end{split}
\end{equation}

We now make the right-hand side explicit. The coefficients
$c_{g,j}=c_{g,j}(u)$, with $u=k^2$, are defined by the principal
part of the Laurent expansion of $H_g$ at the origin:
\[
H_g(z)=\sum_{j=0}^{g}c_{g,j}(u)z^{-(2j+1)}
+\mathcal O(z).
\]
In particular, $c_{g,j}(u)\in\mathbb Q[u]$, and $
c_{g,g}(u)=1,$ $
c_{g,g-1}(u)=\frac{2g-2+(2g+1)u}{6}.
$
Indeed, using the expansions
\[
\operatorname{sn}(z)
=z-\frac{1+u}{6}z^3+\mathcal O(z^5),
\qquad
\operatorname{cn}(z)
=1-\frac{z^2}{2}+\mathcal O(z^4),
\]
we obtain
\[
H_g(z)
=\frac{1}{z^{2g+1}}
+\frac{2g-2+(2g+1)u}{6z^{2g-1}}
+\mathcal O\bigl(z^{-(2g-3)}\bigr).
\]

By definition,
\[
S_{2j+1}(L;\overline{\chi},1)
=(2j+1)!
\sum_{\rho\in L/\Omega}
\overline{\chi}_L(\rho)
\sum_{w\in L}'\frac{
\mathbf e\bigl(\Pi_L((\kappa\circ v)(\rho),w)\bigr)}
{w^{2j+1}}.
\]
Consequently,
\[
S_{2j+1}(L;\overline{\chi},1)
=(2j+1)!
\sum_{m=1}^{f-1}\overline{\chi}(m)
\sum_{\substack{a,b\in\mathbb Z}}^{e}
\frac{\mathbf e(mb/f)}
{\left(b\frac{\omega_1}{f}+a\omega_2\right)^{2j+1}}.
\]

It remains to make explicit the terms involving
$\mathfrak G_1^{(2j)}(\omega_1/2,\overline{\chi},1)$.
For this purpose, we use the expansion
\[
\sum_{w\in L}^{e}
\frac{\mathbf e\bigl(\Pi_L((\kappa\circ v)(\rho),w)\bigr)}
{z+\frac{\omega_1}{2}+w}
=
\sum_{n=0}^{\infty}(-1)^n
\left(
\sum_{w\in L}^{e}
\frac{\mathbf e\bigl(\Pi_L((\kappa\circ v)(\rho),w)\bigr)}
{\left(\frac{\omega_1}{2}+w\right)^{n+1}}
\right)z^n.
\]
It follows that the second sum on the right-hand side of
\eqref{eq:cccc1} can be written as
\[
\begin{split}
\frac{G_\chi}{f}
\sum_{j=0}^{g}c_{g,j}
\sum_{m=1}^{f-1}\overline{\chi}(m)
\sum_{\substack{a\in\mathbb Z\\
b\in\frac f2+\mathbb Z}}^{e}
\frac{\mathbf e(mb/f)}
{\left(b\frac{\omega_1}{f}+a\omega_2\right)^{2j+1}}
\end{split}
\]
and hence, since $f$ is odd,
\[
\begin{split}
\frac{G_\chi}{f}
\sum_{j=0}^{g}c_{g,j}
\sum_{m=1}^{f-1}(-1)^m\overline{\chi}(m)
\sum_{a,b\in\mathbb Z}^{e}
\frac{\mathbf e(mb/f)}
{\left(\left(\frac f2+b\right)
\frac{\omega_1}{f}+a\omega_2\right)^{2j+1}}.
\end{split}
\]
Combining these expressions with \eqref{eq:cccc1}, we obtain
\eqref{eq:eqchi1}.

\bigskip

We first prove a theorem for twisted sums involving $H_g$, which
yields an elliptic analogue of the cotangent-weighted graph sums
studied in \cite{xie2024}.

An important ingredient in our approach to finite elliptic sums
involving $\operatorname{cs}(z)/\operatorname{sn}^{2g}(z)$ is the
Kronecker function, whose definition and fundamental properties
were presented in Section~\ref{BasicKroneckerSeries}.

We may recast the transformation laws \eqref{eq:Hg} in the form
\[
H_g(z+\rho)=\kappa(\rho)H_g(z),
\qquad
\rho\in\mathbb Z\frac{\omega_1}{2}+\mathbb Z\omega_2,
\]
where $
\kappa(\rho):=
\mathbf e\left(\Pi_{\Omega}(\omega_2,\rho)\right).
$
In particular, setting
\[
\Omega':=\mathbb Z\omega_2+\mathbb Z\frac{\omega_1}{2},
\]
we see that $H_g$ satisfies the transformation law
\[
H_g(z+\rho)=\kappa(\rho)H_g(z),
\qquad \rho\in\Omega',
\]
and that all its poles belong to $\Omega'$.

We next investigate the transformation properties of the Kronecker
function $\mathscr K^{\Omega'}$ under translations by elements of
$\Omega'$. Let $\psi\in\mathbb C\setminus\Omega'$ and write
\[
\rho=a\omega_2+b\frac{\omega_1}{2}\in\Omega'.
\]
Decomposing $b$ as $b=2k+\epsilon$, with
$\epsilon\in\{0,1\}$, and applying the transformation law
\eqref{tr}, we obtain
\[
\begin{split}
\mathscr K^{\Omega'}(z+\rho,\psi)
&=
\mathbf e\bigl(\Pi_{\Omega'}(\rho,\psi)\bigr)
\mathscr K^{\Omega'}(z,\psi)=
\mathbf e\left(
\Pi_{\Omega}(\rho,2\psi)
\right)
\mathscr K^{\Omega'}(z,\psi).
\end{split}
\]
Here we have used the fact that $[\Omega':\Omega]=2$.

We now specialize to $\psi=\frac{\omega_2}{2}$, which does not
belong to $\Omega'$. The preceding identity then gives
\begin{equation}\label{eq:newK}
\mathscr K^{\Omega'}\left(z+\rho,\frac{\omega_2}{2}\right)
=
\kappa(\rho)
\mathscr K^{\Omega'}\left(z,\frac{\omega_2}{2}\right),
\qquad \rho\in\Omega'.
\end{equation}
Note also that $\kappa(-\rho)=\kappa(\rho)$.

Finally, differentiating both sides of \eqref{eq:newK} $2g$ times
with respect to $z$, we introduce the auxiliary function
\[
F_g(z):=
\frac{\partial^{2g}}{\partial z^{2g}}
\mathscr K^{\Omega'}\left(z,\frac{\omega_2}{2}\right).
\]
The transformation law \eqref{eq:newK} then yields
\[
F_g(z+\rho)=\kappa(\rho)F_g(z),
\qquad \rho\in\Omega'.
\]

The function $F_g$ is meromorphic, with poles contained in
$\Omega'$. Moreover, by the defining expansion of the Kronecker
function, its Laurent expansion at the origin is given by
\begin{equation}\label{eq:LF}
F_g(z)
=
\frac{(2g)!}{z^{2g+1}}
+\mathcal O(1).
\end{equation}

The auxiliary functions $F_g$ thus provide a means of expressing
$H_g$ as a finite linear combination of derivatives of the
Kronecker function. More precisely, we have the following result.

\begin{theorem}\label{thm:HgF}
With the above notation, we have
\[
H_g(z)=\sum_{k=0}^{g}\frac{c_{g,k}}{(2k)!}F_k(z).
\]
\end{theorem}

\begin{proof}
The function $H_g$ has a pole of order $2g+1$ at the origin.
Moreover, its Laurent expansion at the origin involves only odd
negative powers of $z$.

Consider the function
\[
H_g(z)
-\frac{1}{(2g)!}
\operatorname{Res}_{z=0}\bigl(z^{2g}H_g(z)\bigr)F_g(z).
\]
By construction, its pole at the origin has order at most
$2g-1$. Multiplying this function by $z^{2g-2}$ and taking the
residue at the origin, we see that the resulting residue is
\[
\operatorname{Res}_{z=0}\bigl(z^{2g-2}H_g(z)\bigr).
\]
It follows that, after subtracting a suitable multiple of
$F_{g-1}$, the resulting function has a pole of order at most
$2g-3$. Repeating this argument, we obtain, by induction,
constants $d_g,d_{g-1},\ldots,d_0\in\mathbb C$ such that
the function
\[
L(z):=H_g(z)-\sum_{k=0}^{g}d_kF_k(z)
\]
is holomorphic at the origin.

Furthermore, since $H_g$ and the functions $F_k$ satisfy
the same transformation law, we have
\[
L(z+\rho)=\kappa(\rho)L(z),
\qquad \rho\in\Omega'.
\]
Since all the poles of $L$ are contained in $\Omega'$, this
transformation law implies that $L$ has no poles in $\mathbb C$.
Thus, $L$ is entire.

We now show that $L$ vanishes identically. Since
\[
L(z+\omega_2)=L(z),
\]
the function $L$ is $\omega_2$-periodic and therefore admits
a Fourier expansion
\[
L(z)=\sum_{k\in\mathbb Z}a_k
e^{\frac{2\pi i k}{\omega_2}z}.
\]
On the other hand, the transformation law under translation
by $\frac{\omega_1}{2}$ gives
\[
\begin{aligned}
L\left(z+\frac{\omega_1}{2}\right)
&=
\sum_{k\in\mathbb Z}a_k
e^{2\pi i k\frac{\omega_1}{2\omega_2}}
e^{\frac{2\pi i k}{\omega_2}z}=
-L(z).
\end{aligned}
\]
By the uniqueness of Fourier coefficients, we obtain
\[
a_k\left(
e^{2\pi i k\frac{\omega_1}{2\omega_2}}+1
\right)=0,
\qquad k\in\mathbb Z.
\]
Since $\Im(\omega_1/\omega_2)\neq0$, the exponential factor
cannot equal $-1$ for any nonzero integer $k$. For $k=0$,
the same conclusion follows immediately. Hence $a_k=0$ for
all $k\in\mathbb Z$, and consequently $L\equiv0$.

We have therefore established that
\[
H_g(z)=\sum_{k=0}^{g}d_kF_k(z).
\]
To complete the proof, it remains to identify the coefficients:
\[
d_k=\frac{c_{g,k}}{(2k)!},
\qquad 0\leq k\leq g.
\]
This follows by comparing the principal parts of the Laurent
expansions at the origin.
\end{proof}

We introduce a natural twisted analogue of the Kronecker function:
\[
\mathscr{K}^L(z,\varphi,\widetilde{\chi}_L)
:=
\sum_{w\in L}
\widetilde{\chi}_L(w)
\frac{\mathbf e(\Pi_L(\varphi,w))}{z+w},
\]
where $
\widetilde{\chi}_L(w)
:=
\chi_L(w)\mathbf e(\Pi_L(w,\varphi)).
$

Let $n=[L:\Omega']$, and choose
$w_1,\ldots,w_n$ as a set of representatives of $L/\Omega'$.
Decomposing the sum into cosets of $\Omega'$, we obtain
\[
\begin{split}
\mathscr{K}^L(z,\varphi,\widetilde{\chi}_L)
&=
\sum_{i=1}^n
\sum_{\lambda\in\Omega'}
\widetilde{\chi}_L(\lambda+w_i)
\frac{\mathbf e(\Pi_L(\varphi,\lambda+w_i))}
{z+\lambda+w_i}\\
&=
\sum_{i=1}^n
\widetilde{\chi}_L(w_i)
\mathbf e(\Pi_L(\varphi,w_i))
\mathscr{K}^{\Omega'}(z+w_i,n\varphi)\\
&=
\sum_{i=1}^n
\chi_L(w_i)
\mathscr{K}^{\Omega'}(z+w_i,n\varphi).
\end{split}
\]
Here we have used the periodicity of $\chi_L$ modulo $\Omega'$ and
the relation between the pairings associated with $L$ and
$\Omega'$. Thus, the expression
\[
\sum_{w\in L/\Omega'}
\chi_L(w)\mathscr{K}^{\Omega'}(z+w,n\varphi)
\]
is independent of the choice of representatives and coincides with
$\mathscr{K}^L(z,\varphi,\widetilde{\chi}_L)$.

As a consequence of the preceding theorem, we obtain an expression
for finite elliptic sums involving $H_g$ in terms of twisted
Kronecker functions.

\begin{corollary}\label{cor:cssnchi}
Let $L$ be a lattice in $\mathbb C$ containing $\Omega'$ and
satisfying $2iK'\notin L$, and let $\chi_L$ be a periodic function
on $L$ modulo $\Omega$. Then
\[
\sum_{w\in L/\Omega'}
\chi_L(w)\frac{\operatorname{cs}(w)}
{\operatorname{sn}^{2g}(w)}
=
\sum_{k=0}^g\frac{c_{g,k}}{(2k)!}
\frac{\partial^{2k}}{\partial z^{2k}}
\mathscr{K}^L\left(
0,\frac{\omega_2}{2n},\widetilde{\chi}_L
\right).
\]
\end{corollary}

\begin{proof}
The result follows directly from Theorem~\ref{thm:HgF}.
\end{proof}

We now establish a degeneration formula for the derivatives
\[
\frac{\partial^{2g}}{\partial z^{2g}}
\mathscr K^L\left(0,\frac{\omega_2}{2n},
\widetilde{\chi}_L\right).
\]

\begin{proposition}\label{eq:degeneration}
Assume that $\chi$ is an odd Dirichlet character, and let
$L=\mathbb Z(2K/N)+\Omega'$. Then
\[
\lim_{\Im(\tau)\to\infty}
\frac{\partial^{2g}}{\partial z^{2g}}
\mathscr K^L\left(
0,\frac{\omega_2}{2n},\widetilde{\chi}_L
\right)
=
2(2g)!\left(\frac{N}{\pi}\right)^{2g+1}
L(2g+1,\chi).
\]
\end{proposition}

\begin{proof}
By the transformation law for the Kronecker function, we may write
\[
F_g(z):=
\omega_2^{-2g-1}
\frac{\partial^{2g}}{\partial z^{2g}}
\mathscr K^{\Omega'_\tau}
\left(\frac{z}{\omega_2},\frac12\right),
\]
where
 $
\Omega'_\tau=\mathbb Z+\mathbb Z\tau,
\tau=\frac{\omega_1}{\omega_2}.
$

\smallskip 

Following \cite[Eq.~(14)]{ZagierJacobi}, we use the following
degeneration formula for the Kronecker function. Let
$z\in\mathbb R\setminus\mathbb Z$ and write
$
\varphi=\varphi_1\tau+\varphi_2
\in\mathbb C\setminus\Omega'_\tau.
$
When $\{\varphi_1\}=0$, we have
\[
\lim_{\Im(\tau)\to\infty}
\mathscr K^{\Omega'_\tau}(z,\varphi)
=
\epsilon_1(z)+\epsilon_1(\varphi_2),
\]
where $\epsilon_1(z)=\pi\cot(\pi z)$.

Applying this formula with $\varphi=\frac12$, and noting that
$\{\frac12\}=0$, we obtain
\[
\lim_{\Im(\tau)\to\infty}F_g(z)
=
\pi^{-2g-1}\epsilon_1^{(2g)}(z).
\]

Recall also the Eisenstein series representation $
\epsilon_1(z)=\sum_{m\in\mathbb Z}^{e}\frac{1}{z+m},
$
see \cite{Weil}. Differentiating $2g$ times, we thus obtain
\[
\lim_{\Im(\tau)\to\infty}F_g(z)
=
\pi^{-2g-1}(2g)!
\sum_{m\in\mathbb Z}\frac{1}{(z+m)^{2g+1}}.
\]
The remainder of the proof is similar to that of
Proposition~\ref{eq:propchisn}.
\end{proof}

\section{Twisted sums involving $H_{a,b}$}\label{sec:Hab}

In this section, we consider the functions
\[
H_{a,b}(z)=\frac{\operatorname{sn}^a(bz)}
{\operatorname{sn}^{a+1}(z)},
\]
where $a$ is odd and $b$ is even. These functions are elliptic with
respect to the lattice $
P=\mathbb{Z}(2K)+\mathbb{Z}(2iK').$

Let $p\in(iK'+P)/b$, with $p\neq0$, so $p$ is a pole of $H_{a,b}$. Using the basic properties
of $\operatorname{sn}$ (see \cite{NIST2010}), we obtain
\[
H_{a,b}(z+p)
=\frac{(-1)^\alpha}
{k^a\operatorname{sn}^a(bz)
\operatorname{sn}^{a+1}(z+p)},
\]
where $\alpha\in\mathbb Z$ is such that $
p=\frac{\alpha 2K+iK'+\beta 2iK'}{b},
 \beta\in\mathbb Z.
$

There are $b^2$ distinct classes of poles of $H_{a,b}$ in
$(iK'+P)/b$ modulo $P$. Each of these poles has order $a$.
We write the Laurent expansion at $p$ as
\[
H_{a,b}(z+p)=\sum_{n\geq-a}h^{(a,b)}_{p,n}z^n.
\]
For $n=-a,\ldots,-1$, the coefficients are given by
\[
h^{(a,b)}_{p,n}
=(-1)^\alpha
\sum_{-a\leq j\leq-n}
\frac{b^j}{k^a}\,
\widetilde c^{(a)}_{j+a}\alpha_{p,n-j},
\]
where $\widetilde c^{(a)}_\ell$ are the coefficients in the
Laurent expansion of
$
\frac{z^a}{\operatorname{sn}^a(z)}.
$
These coefficients differ from $c_\ell^{(g)}$, since $a$ is odd
here; moreover, $\widetilde c^{(a)}_\ell=0$ whenever $\ell$ is odd.
We also set
\[
\alpha_{p,\ell}
=\frac{1}{\ell!}
\left.
\frac{d^\ell}{dz^\ell}
\operatorname{sn}^{-a-1}(z)
\right|_{z=p}.
\]

\bigskip

Consider the lattice
\[
L=\mathbb Z(2K)+\mathbb Z\left(\frac{2iK'}{f}\right),
\]
where $f$ is an odd integer with $f\geq3$, or more generally
$4\nmid f$. We can now apply Corollary~\ref{cor:sumSchi}, since
$P\subset L$ and $
S\cap L=\{0\}.
$
The latter equality holds because $b$ is even and $f$ is odd
(or $4\nmid f$).

Let $p\in S\setminus\{0\}$. We expand
\[
\sum_{w\in L}^{e}
\frac{\mathbf e\!\big(\Pi_L((\kappa\circ v)(\rho),w)\big)}
{z+p+w}
=
\sum_{n=0}^{\infty}(-1)^n
\left(
\sum_{w\in L}^{e}
\frac{\mathbf e\!\big(\Pi_L((\kappa\circ v)(\rho),w)\big)}
{(p+w)^{n+1}}
\right)z^n.
\]
Now write
\[
p=\frac{iK'+\alpha 2K+\beta 2iK'}{b},
\qquad
0\leq\alpha,\beta\leq b-1,
\]
and set
\[
h_{(\alpha,\beta),n}^{(a,b)}
:=h_{p,n}^{(a,b)}.
\]
We then have
\[
\sum_{w\in L}^{e}
\frac{\mathbf e\!\big(\Pi_L((\kappa\circ v)(\rho),w)\big)}
{(p+w)^{n+1}}
=
\sum_{\substack{r\in\mathbb Z\\s\in\mathbb Z}}
\frac{\mathbf e(ms/f)}
{\left(
\frac{iK'}{b}
+\frac{\alpha 2K+\beta 2iK'}{b}
+r2K+s\frac{2iK'}{f}
\right)^{n+1}}.
\]
Equivalently,
\[
\sum_{\substack{r\in\mathbb Z\\s\in\mathbb Z}}
\frac{\mathbf e(ms/f)}
{\left(
\left(\frac{\alpha}{b}+r\right)2K
+\left(\frac{1+2\beta}{2b}+\frac{s}{f}\right)2iK'
\right)^{n+1}}
\]
\[
=
\mathbf e\left(-m\frac{1+2\beta}{2b}\right)
\sum_{\substack{r\in\frac{\alpha}{b}+\mathbb Z\\
s\in\frac{1+2\beta}{2b}+\frac1f\mathbb Z}}
\frac{\mathbf e(ms)}
{\left(r(2K)+s(2iK')\right)^{n+1}}.
\]

We therefore obtain
\[
\begin{split}
&\sum_{w\in\Gamma/\Lambda^\vee}
\chi_\Gamma(w)H(w)\\
={}&-\frac{G_\chi}{f}
b^a
{S_1(\Gamma;\overline\chi,1)}\\
&-\chi(-1)\frac{G_\chi}{f}
\sum_{\substack{0\leq\alpha\leq b-1\\
0\leq\beta\leq b-1}}
\sum_{j\geq1}(-1)^{j-1}
h_{(\alpha,\beta),-j}^{(a,b)}
\sum_{m=1}^{f-1}\overline\chi(m)
\mathbf e\left(-m\frac{1+2\beta}{2b}\right)\\
&\qquad\qquad\qquad\times
\sum_{\substack{r\in\frac{\alpha}{b}+\mathbb Z\\
s\in\frac{1+2\beta}{2b}+\frac1f\mathbb Z}}'
\frac{\mathbf e(ms)}
{\left(r(2K)+s(2iK')\right)^j}.
\end{split}
\]
It remains to make the expression for
$S_1(\Gamma;\overline\chi,1)$ explicit. As in the preceding cases,
we obtain
\[
S_1\Gamma;\overline\chi,1)
=
\sum_{m=1}^{f-1}\overline\chi(m)
\sum_{\substack{r\in\mathbb Z\\s\in\mathbb Z}}'
\frac{\mathbf e(ms/f)}
{\left(r2K+s\frac{2iK'}{f}\right)},
\]
where the prime indicates the corresponding Eisenstein summation
convention.

\subsection*{Example: $a=1$, $b=2$}

The poles of
\[
H_{1,2}(z)=\frac{\operatorname{sn}(2z)}{\operatorname{sn}^2(z)}
\]
are located at $z=0$, where the residue is $2$, and at the four
classes
\[
\zeta_i\in
\frac{iK'}{2}+\{0,K,iK',K+iK'\},
\]
each of which has residue $-\tfrac12$. Indeed,
$\operatorname{sn}^2(\zeta_i)=\pm1/k$, and the residue is given by
\[
\frac{(-1)^m}{kb\,\operatorname{sn}^2(\zeta_i)}.
\]
Consequently,
\[
\begin{aligned}
\sum_{w\neq0}\chi(w)\chi'(w)
\frac{\operatorname{sn}(2w)}{\operatorname{sn}^2(w)}
={}&
2\sum_{\mu\neq0}\frac{\chi(\mu)\chi'(\mu)}{\mu}\\
&-\frac12\sum_{i=1}^4\sum_{\mu\in\Gamma}
\frac{\chi(\mu)\chi'(\mu)}{\mu-\zeta_i}.
\end{aligned}
\]

\subsubsection*{Trigonometric limit}

As $K'\to\infty$, the four additional pole classes $\zeta_i$
escape to infinity along the imaginary direction, while
\[
H_{1,2}(z)\rightarrow
\frac{\sin 2z}{\sin^2z}=2\cot z.
\]
Thus, in the trigonometric limit, the contribution from the additional
poles vanishes. This is consistent with $C_{1,2}=0$ in
\cite[Theorem~2.1]{BerndtMathAnn}, which gives
\[
S_1(k,\chi,1,2)=2\sqrt{k}\,h(-k).
\]

\subsubsection*{Example: $a=1$, $b=4$}

In this case, there are $16$ additional pole classes of the form
\[
\frac{iK'+L}{4}.
\]
In the trigonometric limit, we have
\[
\frac{\sin 4z}{\sin^2z}=4\cot z-4\sin 2z.
\]
The term $-4\sin 2z$ is precisely the contribution arising from
these additional poles in the limit.

Now suppose that $f$ is a prime with $f\equiv3\pmod4$, and let
$\chi$ be the Legendre symbol modulo $f$. Since
\[
\sum_{n=1}^{f-1}\chi(n)\sin\frac{2\pi n}{f}=\sqrt f,
\]
we obtain
\[
\begin{aligned}
\sum_{n=1}^{f-1}\chi(n)
\frac{\sin(4\pi n/f)}{\sin^2(\pi n/f)}
&=4\cdot 2\sqrt f\,h-4\sqrt f\\
&=2\sqrt f\,(4h-2).
\end{aligned}
\]
This is twice the Berndt--Zaharescu value
$\sqrt f(4h-2)$, which is expressed as a sum over
$0<n<f/2$ (with $C_{1,4}=1$).



\end{document}